\documentclass{amsart}

\usepackage{mathtools}
\usepackage{paralist}
\usepackage{color}
\usepackage{mathrsfs}
\usepackage{amssymb}
\usepackage{amsmath}
\usepackage{amsfonts}
\usepackage{stmaryrd}
\usepackage{mathtools}
\usepackage{verbatim}
\usepackage{float}
\usepackage{tikz-cd}
\usepackage{enumitem}

\newtheorem*{thma}{Theorem~A}
\newtheorem*{thmb}{Theorem~B}

\newtheorem{theorem}{Theorem}[section]
\newtheorem{lemma}[theorem]{Lemma}
\newtheorem{proposition}[theorem]{Proposition}
\newtheorem{corollary}[theorem]{Corollary}
\newtheorem{claim}[theorem]{Claim}
\newtheorem{subclaim}[theorem]{Subclaim}
\newtheorem{fact}[theorem]{Fact}

\theoremstyle{definition}
\newtheorem{definition}[theorem]{Definition}
\newtheorem{remark}[theorem]{Remark}
\newtheorem{example}[theorem]{Example}
\newtheorem{notation}[theorem]{Notation}

\usepackage[pdftex]{hyperref}
\hypersetup{
    colorlinks=true, 
    linktoc=all,     
    linkcolor=blue,  
    allcolors=blue,
}

\usepackage[framemethod=tikz]{mdframed}

\newcommand{\cf}{\mathrm{cf}}

\newcommand{\bb}{\mathbb}

\newcommand{\mb}{\mathbf}
\newcommand{\mc}{\mathcal}
\newcommand{\power}{\ensuremath{\mathscr{P}}}

\newcommand{\ra}{\rightarrow}
\newcommand{\dlim}{\operatorname{lim}}

\newcommand{\pcon}[1]{\overset{#1}{\frown}}

\title[Generalized Mittag-Leffler conditions]{Generalized Mittag-Leffler conditions and vanishing of higher 
derived limits}
\author[Chris Lambie-Hanson]{Chris Lambie-Hanson}
\address[Lambie-Hanson]{
Institute of Mathematics, 
Czech Academy of Sciences, 
{\v Z}itn{\'a} 25, Prague 1, 
110 00, Czech Republic
}
\email{lambiehanson@math.cas.cz}
\urladdr{https://clambiehanson.github.io}

\author[Raúl Momblona Rodríguez]{Raúl Momblona Rodríguez}
\address[Momblona Rodríguez]{
Independent Researcher, Helsinki, Finland
}
\email{raul.momblona@gmail.com}

\subjclass[2020]{03E05, 03E75, 13D07, 18G10}
\keywords{inverse system, derived limits, Mittag-Leffler condition, Thomason subset}

\thanks{Lambie-Hanson was supported by the Czech Academy of Sciences 
(RVO 67985840) and the GA\v{C}R project 26-22734S. During the time research was conducted, Momblona Rodríguez was a research intern at the Institute of Mathematics, Czech Academy of Sciences. He was supported by an Erasmus+ mobility grant.
The authors thank Ra\'{u}l Alvite Paz\'{o} and Jeffrey Bergfalk for helpful 
conversations about the contents of this paper.}

\thanks{No AI tools were used in any part of this project.}

\begin{document}

\begin{abstract}
  The Mittag-Leffler condition was introduced by Grothendieck as a tool in the study of 
  the derived functors of the inverse limit functor. We introduce a natural family of 
  generalized Mittag-Leffler conditions ($\mathsf{gML}_n$ for $n < \omega$) such that 
  $\mathsf{gML}_0$ is the classical Mittag-Leffler condition and the properties decrease 
  in strength as $n$ increases. We prove that, if $n < \omega$ and $\mb{A}$ is an inverse 
  system of modules indexed by a directed partial order of cofinality $\aleph_n$, then 
  $\mb{A}$ satisfies $\mathsf{gML}_n$ if and only if $\operatorname{lim}^{n+1} (\mb{A} 
  \otimes E) = 0$ for every module $E$, generalizing an analogous result of Emmanouil 
  concerning the classical Mittag-Leffler condition. We use some of the techniques developed 
  in the proof of this result to answer a question of Alvite Paz\'{o} concerning a natural 
  family of inverse systems arising from the study of Thomason subsets of the spectra of 
  rings of polynomials with uncountably many variables. We also give a combinatorial proof 
  of Mitchell's cofinality theorem.
\end{abstract}

\maketitle

\section{Introduction}

It has long been recognized that the behavior of the inverse limit functor and its 
right derived functors ($\operatorname{lim}^n$ for $n < \omega$), introduced by 
Roos in \cite{roos}, are amenable in 
various ways to set-theoretic analysis. An early example of this phenomenon appears in 
the work of Goblot \cite{goblot}, who proved that, if $n$ is a natural number, 
$P$ is a directed partial order of cofinality at most $\aleph_n$, and $\mb{A}$ is an inverse 
system of modules indexed by $P$, then $\operatorname{lim}^{n+2} \mb{A} = 0$. (In the 
special case of $n = 0$, this already followed from the aforementioned work of Roos.)

Shortly after Roos' introduction of the derived functors of the inverse limit, 
Grothendieck isolated the Mittag-Leffler condition and proved that, if $\mb{A}$ is an 
inverse sequence of modules (i.e., an inverse system indexed by $\omega$) and $\mb{A}$ 
satisfies the Mittag-Leffler condition, then $\operatorname{lim}^1 \mb{A} = 0$. A 
straightforward combination of the arguments of Grothendieck and Goblot shows that 
the conclusion of Goblot's result can be improved by one dimension if the Mittag-Leffler 
condition is assumed:

\begin{fact}[Goblot, Grothendieck for $n=0$] \label{fact: goblot_intro}
  Suppose that $n < \omega$, $P$ is a directed partial order of cofinality at most $\aleph_n$, and 
  $\mb{A}$ is an inverse system of modules indexed by $P$ that satisfies the 
  Mittag-Leffler condition. Then 
  \[
    \operatorname{lim}^{n+1} \mb{A} = 0.
  \]
\end{fact}

The converse of Grothendieck's result fails: it is easy to find an inverse sequence 
$\mb{A}$ of abelian groups such that $\mb{A}$ fails to satisfy the Mittag-Leffler 
condition but $\operatorname{lim}^1 \mb{A} = 0$. However, in 1996 Emmanouil proved that, 
for inverse sequences, the Mittag-Leffler condition is equivalent to a certain ``universal" 
vanishing of $\operatorname{lim}^1$:

\begin{fact}[Emmanouil, \cite{emmanouil}]
  Suppose that $R$ is a ring and $\mb{A}$ is an inverse sequence of right 
  $R$-modules. Then the following are equivalent:
  \begin{enumerate}
    \item $\mb{A}$ satisfies the Mittag-Leffler condition;
    \item $\operatorname{lim}^1 \mb{A} \otimes E = 0$ for every left $R$-module $E$;
    \item $\operatorname{lim}^1 \mb{A} \otimes E = 0$, where $E$ is the free left 
    $R$-module of rank $\aleph_0$.
  \end{enumerate}
\end{fact}

The starting point for the present work came out of the question as to whether analogues of 
Emmanouil's theorem hold for inverse systems indexed by directed partial orders of uncountable 
cofinality. Namely, Emmanouil's result shows that, in the case of $n = 0$, strengthening the 
conclusion of Fact \ref{fact: goblot_intro} yields an equivalence rather than simply an 
implication. Does the same hold for positive integers $n$ when restricting our attention to 
directed quasi-orders of cofinality exactly $\aleph_n$? 

It quickly becomes clear 
that the classical Mittag-Leffler condition is too strong in this context: one can 
construct, e.g., an inverse system $\mb{A}$ of abelian groups indexed by a directed partial order 
of cofinality $\aleph_1$ such that $\mb{A}$ fails to satisfy the Mittag-Leffler condition 
and yet $\operatorname{lim}^2 \mb{A} \otimes E = 0$ for every abelian group $E$. This observation leads us to introduce a natural family of generalized Mittag-Leffler conditions. 
We denote these conditions $\mathsf{gML}_n$, for $n < \omega$, where $\mathsf{gML}_0$ is 
the classical Mittag-Leffler condition and the condition $\mathsf{gML}_n$ becomes weaker 
as $n$ increases. With these conditions in hand, we are able to establish the following 
generalization of Emmanouil's theorem:

\begin{thma}
  Suppose that $R$ is a ring, $n < \omega$, and $\mb{A}$ is an inverse system of 
  right $R$-modules indexed by a directed partial order of cofinality $\aleph_n$. 
  Then the following are equivalent:
  \begin{enumerate}
    \item $\mb{A}$ satisfies $\mathsf{gML}_n$;
    \item $\operatorname{lim}^{n+1} \mb{A} \otimes E = 0$ for every left $R$-module $E$;
    \item $\operatorname{lim}^{n+1} \mb{A} \otimes E = 0$, where $E$ is the free 
    left $R$-module of rank $\aleph_n$.
  \end{enumerate}
\end{thma}

In the final section of the paper, we apply some of the techniques developed in the proof 
of Theorem A to answer a question of Ra\'{u}l Alvite Paz\'{o} \cite{raul_personal, raul_paper} 
regarding the behavior of the derived functors of the inverse limit functor on 
inverse systems arising 
naturally from the study of Thomason subsets of the spectra of rings of polynomials 
with uncountably many variables. More precisely, let $F$ be a field. For a cardinal $\kappa$, 
let $X_\kappa$ be a fixed set of $\kappa$-many variables, and let $F[X_\kappa]$ be the 
ring of polynomials over $F$ with variables in $X_\kappa$. Let $P_\kappa$ denote the 
directed partial order of monic monomials over $X_\kappa$, ordered by setting $u \leq v$ if and 
only if $v$ is divisible by $u$. For $u \in P_\kappa$, set 
$A^\kappa_\mu = F[X_\kappa]/\langle u \rangle$, where $\langle u \rangle$ denotes the ideal 
generated by $u$. If $u \leq v$, then we have a natural homomorphism 
$\pi^\kappa_{uv} : A^\kappa_v \ra A^\kappa_u$. This defines an inverse system 
$\mb{A}^\kappa$ (see Section \ref{section: polynomials} for more precise details). 
Alvite Paz\'{o} asked under what conditions the derived functors of the 
inverse limit functor vanish on the systems $\mb{A}^\kappa$. 
We provide a complete answer to this question by showing that 
the $n^{\mathrm{th}}$ derived functor is nonzero if and only if the number of variables is 
precisely $\aleph_n$:

\begin{thmb}
  Let $\kappa$ be a cardinal, and let $\mb{A}^\kappa$ be the inverse system described in 
  the previous paragraph. Then, for every positive integer $n$, the following are equivalent:
  \begin{enumerate}
    \item $\kappa = \aleph_n$;
    \item $\operatorname{lim}^n \mb{A}^\kappa \neq 0$.
  \end{enumerate}
\end{thmb}

In particular, one obtains the conclusion, initially quite surprising to us, that 
adding a large number of variables smoothes out the behavior of the derived limits of 
the inverse limit functor in this setting: if $\kappa$ is at least $\aleph_\omega$, 
then $\operatorname{lim}^n \mb{A}^\kappa = 0$ for every positive integer $n$.

The structure of the article is as follows. In the remainder of the introduction, 
we review some notation and conventions that will be important for the rest 
of the article. In Section \ref{Section: Filtrations}, we introduce some basic facts
about cofinalities of directed sets. In Section \ref{section: inverse_systems}, we 
review basic definitions around inverse systems and the derived functors of the 
inverse limit functor. In Section \ref{section: mitchell}, we recall Mitchell's 
cofinality theorem and provide a new combinatorial proof thereof. In 
Section \ref{Section: Mittag-Leffler}, we discuss the classical Mittag-Leffler condition 
and begin to consider possible generalizations thereof. In Section
\ref{section: gml}, we introduce our generalizations of the Mittag-Leffler condition and 
prove Theorem A. Finally, in Section \ref{section: polynomials}, we prove 
Theorem B.

\subsection{Notation and conventions} 
We refer the reader to \cite{jech} for standard notions in set theory, and to 
\cite{weibel} for general homological algebra. For more extensive background material 
on inverse systems and derived functors of the inverse limit functor, we refer 
the reader to \cite[Part III]{mardesic_book}.

A partial order 
$(P, \leq_P)$ is \emph{directed} if, for all $p,p' \in P$, there is $q \in P$ such that 
$p \leq_P q$ and $p' \leq_P q$. We will use the terms \emph{directed partial order} 
and \emph{directed set} interchangeably. We will often slightly abuse notation 
and denote a partial order $(P, \leq_P)$ simply by its underlying set $P$, and  we 
will sometimes drop the subscript from $\leq_P$ if it is clear from context.
We let $<_P$ denote the strict part of $\leq_P$.

Given a partial order $P$ and $n < \omega$, we let $P^{[n]}$ denote the set of 
$<_P$-increasing sequences of length $n+1$, and we let 
$P^{[<\omega]} = \bigcup \{P^{[n]} \mid n < \omega\}$. Similarly, let 
$P^{[n],w}$ denote the set of $\leq_P$-increasing sequences of length $n+1$
and $P^{[<\omega],w} = \bigcup \{P^{[n],w} \mid n < \omega\}$. We will often identify 
$P^{[0]}$ and $P^{[0],w}$ with $P$. We will think of sequences as functions whose domain 
is the length of the sequence. For example, if $x$ is a 
sequence of length $n < \omega$, then we will implicitly assume that it is of the form 
$x = \langle x(0), x(1), \ldots, x(n-1) \rangle$.
If $P$ is a partial order, $n < \omega$, and $x \in P^{[n],w}$, then we let 
$\min(x)$ denote $x(0)$ and $\max(x)$ denote $x(n)$. If $n \geq 1$, 
$x \in P^{[n],w}$, and $i \leq n$, then $x^i$ denotes the element of $P^{[n-1],w}$ 
obtained by removing the $i^{\mathrm{th}}$ element from $x$, i.e.,
\[
  x^i = \langle x(0), \ldots, x(i-1),x(i+1), \ldots, x(n) \rangle.
\]

We concretely think of each ordinal as the set of all ordinals strictly smaller than it, 
and we identify each cardinal with the least ordinal of its cardinality. In particular, 
a natural number $n$ is thought of as the set $\{0,\ldots,n-1\}$. Given a cardinal 
$\kappa$ of uncountable cofinality, a set $C \subseteq \kappa$ is a \emph{club} in $\kappa$ 
if it is unbounded in $\kappa$ and closed below $\kappa$, where the latter means that, 
for all limit ordinals $\beta < \kappa$, if $C \cap \beta$ is unbounded in $\beta$, 
then $\beta \in C$. A set $S \subseteq \kappa$ is \emph{stationary in $\kappa$} if, 
for every club $C \subseteq \kappa$, we have $C \cap S \neq \emptyset$. 

Given a positive integer $n$, we let $S_n$ denote the symmetric group over $n$. 
For all $\sigma \in S_n$, we let $\mathrm{sgn}(\sigma)$ denote the parity of $\sigma$. 
If $\sigma \in S_n$ and $x$ is a sequence of length $n$, then we let 
$\sigma \cdot x$ denote the result of applying $\sigma $ to $x$, i.e., the 
sequence $\langle x(\sigma(i)) \mid i < n \rangle$.

Given an infinite cardinal $\kappa$ and a set $X$ with $|X| \geq \kappa$, 
$\power_\kappa(X)$ denotes the set $\{a \subseteq X \mid |a| < \kappa\}$. If $\kappa$ 
is a regular uncountable cardinal, a set $C \subseteq \power_\kappa(X)$ is a \emph{club} in 
$\power_\kappa(X)$ if it is
\begin{itemize}
  \item cofinal, i.e., for all $a \in \power_\kappa(X)$, there is $b \in C$ such that 
  $a \subseteq b$;
  \item closed, i.e., for all $\gamma < \kappa$ and all $\subseteq$-increasing 
  sequences $\langle x_\alpha \mid \alpha < \gamma \rangle$ of elements of $C$, 
  we have $\bigcup \{x_\alpha \mid \alpha < \gamma\} \in C$.
\end{itemize}
Again, a set $S \subseteq \power_\kappa(X)$ is stationary in $\power_\kappa(X)$ 
if, for every club $C \subseteq \power_\kappa(X)$, we have $C \cap S \neq \emptyset$.

If $X$ and $Y$ are sets, $f \colon X \ra Y$ is a function, and $A \subseteq X$, 
then we let $f[A]$ denote the image of $A$ under $f$, i.e., 
$\{f(a) \mid a \in A\}$. This is sometimes also denoted $f``A$.

\section{Filtrations and cofinal subsets}\label{Section: Filtrations}

In this section, we review some basic facts and definitions about partial orders. 
\begin{definition}
  Suppose that $P$ is a partial order. The \emph{cofinality} of $P$, denoted 
  $\cf(P)$, is the minimal cardinality of a set $X \subseteq P$ that is 
  \emph{cofinal} in $P$, i.e., such that, for all $p \in P$, there is $q \in X$ 
  such that $p \leq q$.
\end{definition}

\begin{definition}
  Suppose that $\kappa$ is an infinite cardinal and $P$ is a directed set with 
  $\cf(P) = \kappa$. A \emph{nice filtration} of $P$ is a sequence 
  $\langle P_\alpha \mid \alpha < \cf(\kappa) \rangle$ such that
  \begin{enumerate}
    \item for all $\alpha < \cf(\kappa)$, $P_\alpha$ is a directed, 
    $\leq_P$-downward-closed subset of $P$ with $\cf(P_\alpha) < \kappa$;
    \item for all $\alpha < \beta < \cf(\kappa)$, we have $P_\alpha \subseteq P_\beta$;
    \item for all limit ordinals $\beta < \cf(\kappa)$, we have 
    $P_\beta = \bigcup\{P_\alpha \mid \alpha < \beta\}$;
    \item $P = \bigcup \{P_\alpha \mid \alpha < \cf(\kappa)\}$.
  \end{enumerate}
\end{definition}

\begin{proposition} \label{prop: nice_filtration}
  Suppose that $\kappa$ is an infinite cardinal and $P$ is a directed set with 
  $\cf(P) = \kappa$. Then there exists a nice filtration of $P$.
\end{proposition}

\begin{proof}
  Suppose first that $\kappa = \omega$. Then we can find a 
  $\leq_P$-increasing sequence $\langle u_n \mid n < \omega \rangle$ that is 
  cofinal in $P$. For each $n < \omega$, let $P_n := \{v \in P \mid v \leq_P u_n \}$. 
  Then $\langle P_n \mid n < \omega \rangle$ is a nice filtration of $P$.
  
  Suppose now that $\kappa > \omega$. Let $\langle \eta_\alpha \mid \alpha < \cf(\kappa) 
  \rangle$ be a continuous, increasing sequence of ordinals converging to $\kappa$. Let 
  $\theta$ be a sufficiently large regular cardinal, let $\vartriangleleft$ be 
  a well-ordering of $H(\theta)$, and let $\langle M_\alpha \mid \alpha < \cf(\kappa) \rangle$ 
  be a continuous, $\subseteq$-increasing sequence of elementary submodels of $(H(\theta), \in, 
  \vartriangleleft)$ such that
  \begin{itemize}
    \item $P \in M_0$; 
    \item for all $\alpha < \cf(\kappa)$, we have $\eta_\alpha \subseteq M_\alpha$ and 
    $|M_\alpha| < \kappa$.
  \end{itemize}
  Let $M := \bigcup \{M_\alpha \mid \alpha < \cf(\kappa)\}$, and note that $\kappa \subseteq 
  M$. Let $X$ be the $\vartriangleleft$-least cofinal subset of $P$ of cardinality $\kappa$, 
  and let $f:\kappa \ra X$ be the $\vartriangleleft$-least bijection. Then 
  $X, f \in M_0$ by elementarity. Since $\kappa \subseteq M$, it follows that 
  $X \subseteq M$.
  
  For each $\alpha < \cf(\kappa)$, let $P_\alpha$ be the $\leq_P$-downward closure of 
  $P \cap M_\alpha$. By elementarity, $P_\alpha$ is directed and, since 
  $P \cap M_\alpha$ is cofinal in $P_\alpha$, we have $\cf(P_\alpha) < \kappa$.
  The fact that the sequence $\langle M_\alpha \mid \alpha < \cf(\kappa) \rangle$ is 
  $\subseteq$-increasing and continuous implies the same of $\langle P_\alpha \mid \alpha 
  < \cf(\kappa) \rangle$. Finally, since $X \subseteq M$ and $X$ is cofinal in $P$, it 
  follows that $P = \bigcup \{P_\alpha \mid \alpha < \cf(\kappa)\}$.
\end{proof}

A similar proof yields the following slightly stronger result.

\begin{proposition} \label{prop: nice_nice_filtration}
  Suppose that $\kappa$ is an infinite cardinal and $P$ is a directed 
  set with $\cf(P) = \kappa$. Then there exists a cofinal subset $P' \subseteq 
  P$ and a nice filtration $\langle P'_\beta \mid \beta < \cf(\kappa) \rangle$ 
  of $P'$ such that
  \begin{itemize}
    \item $|P'| = \kappa$; and
    \item for all $\beta < \cf(\kappa)$, $|P'_\beta| < \kappa$.
  \end{itemize}
\end{proposition}

\begin{proof}
  If $\kappa = \omega$, then let $\langle u_n \mid n < \omega \rangle$ be 
  $\leq_P$-increasing and cofinal in $P$. Let $P' = \{u_n \mid n < \omega\}$ 
  and, for $n < \omega$, let $P'_n = \{u_m \mid m \leq n\}$. 
  
  Suppose now that $\kappa > \omega$. Let $\langle \eta_\alpha \mid \alpha < 
  \cf(\kappa) \rangle$, $\theta$, and $\langle M_\alpha \mid \alpha 
  < \cf(\kappa) \rangle$ be as in the proof of Proposition \ref{prop: nice_filtration}. 
  For each $\alpha < \cf(\kappa)$, let $Q_\alpha$ be the set of all 
  $u \in P \cap M_{\alpha + 1}$ such that $u$ is not in the $\leq_P$-downward 
  closure of $P \cap M_\alpha$. For all $\beta < \kappa$, let 
  $P'_\beta = \bigcup \{Q_\alpha \mid \alpha < \beta\}$,
  and let $P' = \bigcup \{Q_\alpha \mid \alpha < \kappa\}$.
  It is easily verified that $P'$ and $\langle P'_\beta \mid \beta < \kappa 
  \rangle$ are as desired.
\end{proof}

\section{Inverse systems and derived limits} \label{section: inverse_systems}

Fix a ring $R$, and let $\mathsf{Mod}$ denote the category of right $R$-modules. 

\begin{definition}
  Suppose that $P$ is a partial order. An \emph{inverse system of (right) 
  $R$-modules indexed by $P$} is a structure of the form 
  \[
    \mb{A} = \langle A_p, \pi^A_{pq} \mid p,q \in P, ~ p \leq q \rangle
  \] 
  such that
  \begin{enumerate}
    \item for all $p \in P$, we have $A_p \in \mathsf{Mod}$;
    \item for all $p \leq q$ in $P$, $\pi^A_{pq}\colon A_q \ra A_p$ is a module 
    homomorphism;
    \item for all $p \leq q \leq r$ in $P$, we have $\pi^A_{pr} = 
    \pi^A_{pq} \circ \pi^A_{qr}$.
  \end{enumerate}
\end{definition}

The superscript in the notation $\pi^A_{pq}$ may be omitted when it is clear from 
context. We let $\mathsf{Mod}^{P^{\mathrm{op}}}$ denote the class of all inverse 
systems of $R$-modules indexed by $P$.\footnote{This notation reflects the fact that 
inverse systems of $R$-modules indexed by $P$ are simply functors from the opposite 
category of $P$ to $\mathsf{Mod}$.} The following notion of morphism turns it into an 
abelian category.

\begin{definition}
  Suppose that $P$ is a partial order and $\mb{A},\mb{B} \in 
  \mathsf{Mod}^{P^{\mathrm{op}}}$. Then 
  $\mb{f}$ is a \emph{level morphism from $\mb{A}$ to $\mb{B}$} (denoted 
  $\mb{f} \colon \mb{A} \ra \mb{B}$) if it is of the form $\mb{f} = \langle f_p \mid 
  p \in P \rangle$ such that
  \begin{enumerate}
    \item for all $p \in P$, $f_p \colon A_p \ra B_p$ is a module homomorphism;
    \item for all $p \leq q$ in $P$, we have $\pi^B_{pq} \circ f_q = 
    f_p \circ \pi^A_{pq}$.
  \end{enumerate}
\end{definition}

\begin{remark}
  When proving theorems in the remainder of the paper, we will assume that $R$ is 
  an arbitrary ring. However, when constructing examples, we will 
  often work for concreteness in the specific case $R = \bb{Z}$, in which case 
  we will denote $\mathsf{Mod}$ as $\mathsf{Ab}$ and $\mathsf{Mod}^{P^{\mathrm{op}}}$ as 
  $\mathsf{Ab}^{P^{\mathrm{op}}}$.
\end{remark}

Fix for the remainder of this section an arbitrary directed set $P$. Given 
an inverse system $\mb{A} \in \mathsf{Mod}^{P^{\mathrm{op}}}$, we can form its \emph{inverse limit} 
(or, simply, its \emph{limit}) $\operatorname{lim} \mb{A} \in \mathsf{Mod}$. 
This can be defined categorically via a universal property, but it also admits a 
useful concrete characterization as a submodule of the module $\prod_{p \in P} A_p$. 
Namely,
\[
  \operatorname{lim} \mb{A} = \left\{c \in \prod_{p \in P} A_p ~ \middle| ~ 
  \forall p,q \in P ~ [p \leq_P q \Rightarrow c(p) = \pi^A_{pq}(c(q))]\right\}.
\]
We will take this to be the definition of $\operatorname{lim} \mb{A}$ throughout 
this paper. 

If $\mb{A}, \mb{B} \in \mathsf{Mod}^{P^{\mathrm{op}}}$, then a level morphism $\mb{f}:\mb{A} \ra 
\mb{B}$ induces a module homomorphism $\operatorname{lim} \mb{f} \colon 
\operatorname{lim} \mb{A} \ra \operatorname{lim} \mb{B}$ by sending an element 
$c \in \operatorname{lim} \mb{A}$ to the element $d \in 
\operatorname{lim} \mb{B}$ defined by setting $d(p) = f_p(c(p))$ for 
all $p \in P$. The inverse limit therefore becomes a functor 
from $\mathsf{Mod}^{P^{\mathrm{op}}}$ to $\mathsf{Mod}$. It is a left exact functor but in general 
is not fully exact. It therefore has (right) derived functors 
$\operatorname{lim}^n \colon \mathsf{Mod}^{P^{\mathrm{op}}} \ra \mathsf{Mod}$ for $n < \omega$, with 
$\operatorname{lim}^0 \cong \operatorname{lim}$. For concision, we will often 
refer to these functors simply as \emph{derived limits}.

We now recall a characterization of the derived limit functors due independently 
to N\"{o}beling \cite{nobeling} and Roos \cite{roos} (see also 
\cite[\S 11.5]{mardesic_book}). Fix for now an inverse system 
$\mb{A} \in \mathsf{Mod}^{P^{\mathrm{op}}}$. 
For each $n < \omega$, define 
$K^n(\mb{A})$ (which we will denote simply by $K^n$ when $\mb{A}$ is clear from 
context) by 
\[
  K^n = \prod_{x \in P^{[n]}} A_{x(0)}.
\]
Recall that, if $0 < n < \omega$, $x \in P^{[n]}$, and $i \leq n$, then $x^i$ denotes 
the element of $P^{[n-1]}$ obtained by removing the $i^{\mathrm{th}}$ element from $x$.
For all $0 < n < \omega$, define a module homomorphism $\partial^n : K^{n-1} \ra 
K^n$ by setting, for all $c \in K^{n-1}$ and $x \in P^{[n]}$,
\begin{align} \label{align: boundary}
  \partial^n(c)(x) = \pi^A_{x(0)x(1)}(c(x^0)) + \sum_{i=1}^n (-1)^i c(x^i).
\end{align}

\begin{remark} \label{remark: readability}
  We introduce here a notational convention to improve the readability of 
  expressions such as that in line (\ref{align: boundary}) by repressing 
  explicit applications of the transition maps $\pi^A_{pq}$. 
  Suppose that $\langle p_i \mid i \leq n \rangle$ is a finite sequence of elements 
  of $P$ and, for each $i \leq n$, we are given a $u_i \in A_{p_i}$. 
  If $q \in P$ is such that $q \leq_P p_i$ for all $i \leq n$, then we can 
  ``add" the entries in $\langle u_i \mid i \leq n \rangle$ by first projecting them 
  down to $A_q$ and then adding them in $A_q$. We will denote this ``sum" 
  by $\left(\sum_{i \leq n} u_i \right)_q$, i.e.,
  \[
    \left(\sum_{i \leq n} u_i \right)_q = \sum_{i \leq n} \pi^A_{qp_i}(u_i).
  \]
  In practice, the element $q$ will be clear from context and we will omit it in the 
  notation. For example, we will typically write line (\ref{align: boundary}) as
  \[
    \partial^n(c)(x) = \sum_{i \leq n} (-1)^i c(x^i).
  \]
  Here it is implicit that the sum on the right-hand side is to be calculated in $A_{x(0)}$, 
  since $\partial^n(c)(x)$ is, by definition, meant to be an element of $A_{x(0)}$.
\end{remark}

It is readily verified that, for all $0 < n < \omega$, we have
$\partial^{n+1}\partial^n = 0$, i.e., the sequence
\[
  0 \ra K^0 \xrightarrow{\partial^1} K^1 \xrightarrow{\partial^2} K^2 \ra \cdots
\]
is a cochain complex, which we denote by $K$ (or $K(\mb{A})$ if the dependence on 
$\mb{A}$ needs to be made explicit). Let $K^{-1}$ denote the module $0$ (i.e., 
the one-element module) and $\partial^0$ denote the zero map from 
$0$ to $K^0$. It turns out that the derived limits of 
$\mb{A}$ can be computed via the cohomology of $K(\mb{A})$. Recall that, given 
$K$ as above and $n < \omega$, $\mathrm{H}^n K$ is defined to be 
\[
  \mathrm{H}^n K = \frac{\operatorname{ker}\partial^{n+1}}{\operatorname{im} \partial^n}.
\]

\begin{fact}[N\"{o}beling, Roos]
  Suppose that $P$ is a directed set and $\mb{A} \in \mathsf{Mod}^{P^{\mathrm{op}}}$. 
  Then, for all $n < \omega$, we have
  \[
    \operatorname{lim}^n \mb{A} \cong \mathrm{H}^n K(\mb{A}).
  \]
\end{fact}

Cocycles and coboundaries in $K$ can be given combinatorial characterizations 
as certain families that are \emph{coherent} and \emph{trivial}, respectively.

\begin{definition}
  Let $P$ be a directed set, and fix $\mb{A} \in \mathsf{Mod}^{P^{\mathrm{op}}}$ and 
  $0 < n < \omega$. 
  We refer to elements of $K^{n-1}$ as \emph{$n$-families from $\mb{A}$} (or simply 
  \emph{$n$-families}, if $\mb{A}$ is clear from context). An $n$-family $c$ is 
  \begin{itemize}
    \item \emph{coherent} if $\partial^n c = 0$, i.e., for all $y \in P^{[n]}$, we have
    \[
      \sum_{i\leq n} (-1)^i c(y^i) = 0;
    \]
    \item \emph{trivial} if there exists an $(n-1)$-family $b$ such that 
    $\partial^{n-1} b = c$, i.e., for all $x \in P^{[n-1]}$, we have
    \[
      c(x) = \sum_{i < n} (-1)^i d(x^i).
    \]
    In this case we say that $d$ \emph{trivializes} $c$.
  \end{itemize}
\end{definition}

It now follows that, for all $0 < n < \omega$, $\operatorname{lim}^n \mb{A}$ is 
isomorphic to the quotient of the module of all coherent $(n+1)$-families by the 
module of all trivial $(n+1)$-families; we will in fact take this as the 
definition of $\operatorname{lim}^n \mb{A}$. In particular, we have 
$\operatorname{lim}^n \mb{A} = 0$ 
if and only if every coherent $(n+1)$-family from $\mb{A}$ is trivial. Note also 
that a coherent $1$-family is simply an element of $\operatorname{lim} \mb{A}$, and 
that there is precisely one trivial $1$-family, namely the family taking constant 
value $0$. Given a coherent $c \in K^n(\mb{A})$, we let $[c]$ denote its equivalence 
class in $\operatorname{lim}^n \mb{A}$.

As usual, given a short exact sequence
\[
  0 \ra \mb{A} \xrightarrow{\mb{f}} \mb{B} \xrightarrow {\mb{g}} \mb{C} \ra 0
\]
in $\mathrm{Mod}^{P^{\mathrm{op}}}$, application of $\operatorname{lim}$ yields a 
long exact sequence

\begin{figure}[H]
    \centering
    \begin{tikzcd} 
      0 \rar & \dlim \textbf{A} \rar{\dlim \mb{f}} & \dlim \textbf{B} 
      \rar{\dlim \mb{g}} & \dlim \textbf{C} \ar[out=-20, in=160]{dll} \\ &
      \dlim^1 \textbf{A} \rar{\dlim^1 \mb{f}} & \dlim^1 \textbf{B} 
      \rar{\dlim^1 \mb{g}} & \dlim^1 \textbf{C} \ar[out=-20, in=160]{dll} \\ &
      \dlim^2 \textbf{A} \rar{\dlim^2 \mb{f}} & \dlim^2 \textbf{B} 
      \rar{\dlim^2 \mb{g}} & \dlim^2 \textbf{C} \ar[out=-20, in=160]{dll}\\ &
      \dlim^3 \textbf{A} \rar &  \cdots \quad \quad  &
    \end{tikzcd}
\end{figure}

Given our characterization of $\operatorname{lim}^n$, it is easy to concretely 
specify the maps in this long exact sequence. First, for all $0 < n < \omega$, 
$\dlim^n \mb{f}$ can be described as follows. For all coherent $c \in K^n(\mb{A})$, 
define $c_f \in K^n(\mb{B})$ by letting, for all $x \in P^{[n]}$, 
$c_f(x) = f_{x(0)}(c(x))$. Then set $(\dlim^n \mb{f})([c]) = [c_f]$. Define 
$\dlim^n \mb{g}$ in the analogous way. Finally, for all $n < \omega$, define the linking map 
$\partial: \dlim^n \mb{C} \ra \dlim^{n+1} \mb{A}$ as follows. For ease of notation, 
by renaming if necessary, assume that, for all $p \in P$, $A_p$ is a submodule of 
$B_p$, $f_p$ is the inclusion map, $C_p = B_p/A_p$, and $g_p$ is the quotient map.
Fix a coherent $c \in K^n(\mb{C})$. We define a coherent 
$c_\partial \in K^{n+1}(\mb{A})$ as follows. First, for each $x \in P^{[n]}$, 
we have $c(x) \in B_{x(0)}/A_{x(0)}$, so we can fix $b_x \in B_{x(0)}$ such that 
$c(x) = [b_x]$. By the coherence of $c$, we know that, for all $y \in P^{[n+1]}$, we have
\[
  \sum_{i \leq n+1} (-1)^i b_{y^i} \in A_{y(0)}
\]
(recall here the notational conventions introduced in Remark \ref{remark: readability}). 
We can therefore set $c_\partial(y) = \sum_{i \leq n+1} (-1)^i b_{y^i}$, and then set 
$\partial([c]) = [c_\partial]$. We leave to the reader the routine diagram-chasing 
in the verification that these maps are well-defined and yield a long exact sequence 
as desired.

\section{Mitchell's cofinality theorem} \label{section: mitchell}

In this section, we recall Mitchell's cofinality theorem, an important early 
theorem in the study of derived limits, and provide a purely combinatorial proof 
thereof. 

Suppose that $P$ and $Q$ are directed sets and $g:Q \ra P$ is an 
order-preserving map whose range is cofinal in $P$. This induces a functor 
$g^\ast : \mathrm{Mod}^{P^{\mathrm{op}}} \ra \mathrm{Mod}^{Q^{\mathrm{op}}}$ 
as follows: for all $\mb{A} \in \mathrm{Mod}^{P^{\mathrm{op}}}$, we let 
$g^\ast(\mb{A}) = \langle A^\ast_q, \pi^\ast_{qr} \mid q,r \in Q, ~ q \leq r \rangle$, 
where, for all $q \leq r$, we set $A^\ast_q = A_{g(q)}$ and 
$\pi^\ast_{qr} = \pi^A_{g(q)g(r)}$. If $\mb{f} : \mb{A} \ra \mb{B}$ is a morphism 
in $\mathrm{Mod}^{P^{\mathrm{op}}}$, then $g^\ast(\mb{f}) = \langle f^\ast_q \mid 
q \in Q \rangle$ is defined by letting $f^\ast_q = f_{g(q)}$ for all $q \in Q$.

The following is Mitchell's cofinality theorem. 

\begin{fact}[Mitchell, \cite{mitchell_cohomological_dimension}] \label{fact: mitchell}
  Suppose that $P$ and $Q$ are directed sets, $g:Q \ra P$ is an order-preserving 
  cofinal map, and $\mb{A} \in \mathsf{Mod}^P$. Then, for all $n \geq 0$, we 
  have 
  \[
    \operatorname{lim}^n \mb{A} \cong \operatorname{lim}^n g^*(\mb{A}).
  \]
\end{fact}

The proofs of this theorem appearing in 
the literature are highly abstract and algebraic in nature. We provide here 
a more concrete combinatorial proof, as the tools developed therein will pay dividends 
in our later arguments. We begin by proving the special case in which 
$g$ is injective. As we will see, the general case will then follow easily.

To prepare for the general case, we will need to broaden our scope slightly from 
directed sets to directed quasi-orders. Recall that a quasi-order is a pair 
$(P, \leq_P)$ such that $\leq_P$ is a reflexive, transitive relation on $P$. 
If $P$ is a quasi-order and $p,q \in P$, then we write $p <_P q$ to assert that 
$p \leq_P q$ but $q \not\leq_P p$. All of our notational conventions regarding 
partial orders apply without change to quasi-orders, and, given a quasi-order $P$, 
we can define the category $\mathrm{Mod}^{P^{\mathrm{op}}}$ in exactly the same 
way as if $P$ were a poset. 

Given a directed quasi-order $P$ and an $\mb{A} \in \mathrm{Mod}^{P^{\mathrm{op}}}$, 
we define a cochain complex $K_w(\mb{A})$ in a similar way to $K(\mb{A})$, but 
using $P^{[n],w}$ in place of $P^{[n]}$. More precisely, for all $n < \omega$, let
\[
  K^n_w(\mb{A}) = \prod_{x \in P^{[n],w}} A_{x(0)}.
\]
Define module homomorphisms $\partial^n \colon K^{n-1}_w(\mb{A}) \ra K^n_w(\mb{A})$ 
precisely as in the definition of $K(\mb{A})$ in Section \ref{section: inverse_systems}. 
As in the previous setting, we call elements $c \in K^n_w(\mb{A})$ \emph{coherent} if 
$\partial^{n+1}(c) = 0$ and \emph{trivial} if there exists $b \in K^{n-1}_w(\mb{A})$ 
for which $\partial^n(b) = c$.
We will again be interested in the cohomology groups 
$\mathrm{H}^n(K_w(\mb{A}))$.\footnote{It turns out that $\mathrm{H}^n(K^n_w(\mb{A}))$ 
is in fact $\operatorname{lim}^n \mb{A}$, i.e., it does not matter whether one works with 
strictly or weakly increasing sequences in the definition of $K(\mb{A})$. This can be 
proved using arguments very similar to those in this article, but we leave this to the 
interested reader.}

Suppose for now that $(P, \leq_P)$ is a directed quasi-order
and $(Q,\leq_Q)$ is a directed set such that 
\begin{itemize}
  \item $Q$ is a $\leq_P$-cofinal subset of $P$;
  \item $\leq_P \restriction Q^2$ extends $\leq_Q$.
\end{itemize}
Then the inclusion $\iota:Q \ra P$ is a cofinal, order-preserving map, 
yielding a functor $\iota^\ast : \mathrm{Mod}^{P^{\mathrm{op}}} \ra 
\mathrm{Mod}^{Q^{\mathrm{op}}}$, which takes every inverse system $\mb{A}$
indexed by $P$ to what we refer to as its restriction to $Q$, denoted 
$\mb{A} \restriction Q$. For every 
$\mb{A} \in \mathrm{Mod}^{P^{\mathrm{op}}}$ and every $n < \omega$, 
this also induces a map $\iota^n_A : K_w^n(\mb{A}) \ra K^n(\mb{A} \restriction Q)$ 
defined by taking each $c \in K_w^n(\mb{A})$ to $c \restriction Q^{[n]} \in 
K^n(\mb{A} \restriction Q)$. We now show that $\iota^n_A$ induces an isomorphism between 
$\mathrm{H}^n(K_w(\mb{A}))$ and $\operatorname{lim}^n \mb{A} \restriction Q$.

\begin{theorem} \label{theorem: injective_mitchell}
  Let $P$, $Q$, $\iota$, and $\mb{A}$ be as above. For every $n < \omega$, the 
  map
  \[
    \phi^n : \mathrm{H}^n(K_w(\mb{A})) \ra \operatorname{lim}^n \mb{A} \restriction 
    Q
  \]
  defined by setting $\phi^n([c]) = [\iota^n_A(c)]$ for all coherent $c \in 
  K^n(\mb{A})$ is a (well-defined) module isomorphism.
\end{theorem}

\begin{proof}
  If $n = 0$, then the conclusion is immediate from the definitions, so fix a positive 
  integer $n$. It is clear that, for every $c \in K_w^n(\mb{A})$, if $c$ is 
  coherent (resp.\ trivial), then $\iota^n_A(c) \in K^n(\mb{A} \restriction Q)$ 
  is coherent (resp.\ trivial). It follows that $\phi^n$ is a well-defined 
  module homomorphism from $\mathrm{H}^n(K_w(\mb{A}))$ to 
  $\operatorname{lim}^n \mb{A} \restriction Q$. We now show in turn that 
  $\phi^n$ is surjective and injective.
  
  \begin{claim} \label{claim: surjective}
    For every coherent $c \in K^n(\mb{A} \restriction Q)$, there is 
    a coherent $c^\ast \in K_w^n(\mb{A})$ such that $\iota^n_A(c^\ast) = c$.
  \end{claim}
  
  \begin{proof}
    Fix a coherent $c \in K^n(\mb{A} \restriction Q)$. Extend $c$ to be defined on all 
    elements of $Q^{[n],w}$ by setting $c(x) = 0$ for all non-injective 
    $x \in Q^{[n],w}$. Note that this preserves coherence, i.e., for all 
    $y \in Q^{[n+1],w}$, we have
    \[
      \sum_{i \leq n+1} (-1)^i c(y^i) = 0.
    \]
    Recall that $\power_\omega(P)$ denotes the set of all finite subsets of $P$. Fix a function 
    $F : \power_\omega(P) \ra Q$ such that
    \begin{itemize}
      \item for all $p \in P$, we have $p \leq_P F(\{p\})$;
      \item for all nonempty $u \subseteq v$ in $\power_\omega(P)$, we have 
      $F(u) \leq_Q F(v)$;
      \item for all nonempty $u \in \power_\omega(Q)$ such that $u$ is linearly 
      ordered by $\leq_Q$, $F(u)$ is the $\leq_Q$-maximum element of $u$.
    \end{itemize}
    It is routine to construct such a function, using the fact that $Q$ is directed 
    and cofinal in $P$. Extend $F$ to be defined on all finite sequences from $P$ 
    as follows: if $x \in P^{<\omega}$ is a sequence of length $m < \omega$, then let 
    $F(x) = F(\{x(i) \mid i < m\})$.
    
    Given $m < \omega$ and a sequence $x \in P^{<\omega}$ of length $m+1$, let 
    \begin{align*}
      F^\ast(x) &= \langle F(\langle x(i) \mid i \leq j\rangle) \mid j \leq m \rangle \\ &= 
      \langle F(x\restriction 1), F(x \restriction 2 ), \ldots, 
      F(x)    
      \rangle.
    \end{align*}
    Note in particular that $F^\ast(x)$ is an element of $Q^{[m],w}$.
    
    Recall that, for every positive integer $m$, $S_m$ is the symmetric group over $m$.
    Now, to define $c^\ast \in K_w^n(\mb{A})$, fix an arbitrary $x \in P^{[n],w}$, and set
    \[
      c^\ast(x) = \sum_{\sigma \in S_{n+1}} \mathrm{sgn}(\sigma) 
      c(F^\ast(\sigma \cdot x)).
    \]
    Note that, for all $\sigma \in S_{n+1}$, 
    all entries in $F^\ast(\sigma \cdot x)$ are $\leq_P$-above $x(0)$, 
    so, recalling Remark \ref{remark: readability}, $c^\ast(x)$ is indeed in $A_{x(0)}$.
    
    For all $x \in Q^{[n]}$, the properties of $F$ imply that
    \begin{itemize}
      \item the identity is the only permutation $\sigma \in S_{n+1}$ for which 
      $F^\ast(\sigma \cdot x)$ is injective; and
      \item $F^\ast(x) = x$.
    \end{itemize}
    It follows that $\iota^n_A(c^\ast) = c^\ast \restriction Q^{[n]} = c$. 
    
    It remains to verify that $c^\ast$ is coherent. To this end, fix 
    $y \in P^{[n+1],w}$. Then 
    \[
      \sum_{i \leq n+1} (-1)^i c^\ast(y^i) = 
      \sum_{i \leq n+1} (-1)^i \sum_{\sigma \in S_{n+1}} \mathrm{sgn}(\sigma) 
      c(F^\ast(\sigma \cdot y^i)).
    \]
    Note that a permutation $\tau \in S_{n+2}$ can be uniquely determined by first 
    choosing an $i \leq n+1$ such that $\tau(n+1) = i$ and then determining 
    $\tau \restriction (n+1)$ by applying a permutation $\sigma \in S_{n+1}$ to 
    $(n+2) \setminus \{i\}$. It is readily checked that the parity of a permutation 
    $\tau$ formed in this way is precisely $(-1)^{n+i+1} \mathrm{sgn}(\sigma)$, 
    and that $F^\ast(\sigma \cdot y^i) = (F^\ast(\tau \cdot y))^{n+1}$. We 
    therefore have
    \begin{align} \label{align: up_dimension}
      \sum_{i \leq n+1} (-1)^i \sum_{\sigma \in S_{n+1}} \mathrm{sgn}(\sigma) 
      c(F^\ast(\sigma \cdot y^i)) = \sum_{\tau \in S_{n+2}} (-1)^{n+1} 
      \mathrm{sgn}(\tau) c\left((F^\ast(\tau \cdot y))^{n+1}\right).
    \end{align}
    
    We now take a slight detour to argue that
    \begin{align} \label{align: first_n}
      \sum_{\tau \in S_{n+2}} \mathrm{sgn}(\tau) \sum_{i \leq n} 
      (-1)^i c((F^\ast(\tau \cdot y))^i) = 0.
    \end{align}
    To see this, fix $\tau \in S_{n+2}$ and $i \leq n$. Let $\tau' = 
    (i,i+1) \circ \tau$, where $(i,i+1)$ is the permutation that swaps $i$ and $i+1$ and is the 
    identity elsewhere. Then $\tau$ and $\tau'$ have opposite parity, and 
    $F^\ast(\tau \cdot y)^i = F^\ast(\tau' \cdot y)^i$. Letting $S_{n+2}^+$ 
    and $S_{n+2}^-$ denote the elements of $S_{n+2}$ with positive and negative 
    parity, respectively, we therefore have
    \[
      \sum_{\tau \in S_{n+2}^+} \sum_{i \leq n}(-1)^i c((F^\ast(\tau \cdot y))^i) 
      = \sum_{\tau \in S_{n+2}^-} \sum_{i \leq n}(-1)^i c((F^\ast(\tau \cdot y))^i),
    \]
    and the desired conclusion follows.

  By adding the expression on the left-hand side of line (\ref{align: first_n}) (which 
  equals $0$) to that on the right-hand side of line (\ref{align: up_dimension}) 
  (which equals $\sum_{i \leq n+1} (-1)^i c^\ast(y^i)$), we obtain
  \[
    \sum_{i \leq n+1} (-1)^i c^\ast(y^i) = \sum_{\tau \in S_{n+2}} \mathrm{sgn}(\tau) 
    \sum_{i \leq n+1} (-1)^i c\left(F^\ast(\tau \cdot y)^i\right).    
  \]
  For each $\tau \in S_{n+2}$, the coherence of $c$ implies that 
  $\sum_{i \leq n+1} (-1)^i c\left(F^\ast(\tau \cdot y)^i\right) = 0$, and hence 
  $\sum_{i \leq n+1} (-1)^i c^\ast(y^i) = 0$, as desired.
  \end{proof}
  
  The previous claim established the surjectivity of $\phi_n$.
  The next claim will show that it is injective.
  
  \begin{claim} \label{claim: injective}
    For every coherent $c \in K_w^n(\mb{A})$, if $\iota^n_A(c)$ is trivial, 
    then $c$ is trivial.
  \end{claim}
  
  \begin{proof}
    Fix a coherent $c \in K_w^n(\mb{A})$, and suppose that $\iota^n_A(c)$ is trivial. 
    Fix $b \in K^{n-1}(\mb{A} \restriction Q)$ that trivializes $\iota^n_A(c)$.
    We will define $b^\ast \in K^{n-1}(\mb{A})$ that trivializes $c$. This will 
    require quite a bit of preliminary groundwork; the arguments will 
    closely follow those in \cite[\S 6]{svhdl}.
    
    Given two finite sequences $x$ and $y$, let $x \trianglelefteq y$ denote the 
    assertion that $x$ is a subsequence of $y$, i.e., if $x$ has length $j$ 
    and $y$ has length $k$, then $x \trianglelefteq y$ if and only if 
    there is an injective order-preserving map $e \colon j \ra k$ such that, for all 
    $i < j$, we have $x(i) = y(e(i))$. We let $x \triangleleft y$ denote the 
    assertion that $x$ is a strict subsequence of $y$.
    
    Fix a function $F: P^{<\omega} \ra Q$ such that
    \begin{enumerate}
      \item for all $p \in P$, we have $p \leq_P F(\langle p \rangle)$;
      \item for all nonzero sequences $x,y \in P^{<\omega}$, if $x \triangleleft y$, 
      then $F(x) <_Q F(y)$;
      \item for all $m < \omega$, all $x \in P^{<\omega}$ of length $m$, and all 
      $\sigma \in S_m$, we have $F(x) = F(\sigma \cdot x)$.
    \end{enumerate}
    It is again routine to construct such a function. For $x \in P^{<\omega}$, define 
    $F^\ast(x)$ as in the proof of Claim \ref{claim: surjective}. Note now that, if 
    $x \in P^{<\omega}$ has length $m+1$, then $F^\ast(x) \in Q^{[m]}$.
    
    Let $G$ be the free abelian group on $P^{[<\omega],w}$; for each $x \in 
    P^{[<\omega],w}$, let $e(x)$ denote the basis element of $G$ associated with 
    $x$. For each $n < \omega$, let $G_n$ be the subgroup of $G$ generated 
    by $\{e(x) \mid x \in P^{[n],w}\}$.
    
    Given $x \in P^{[<\omega],w}$ and $p \in P$ such that $\max(x) \leq_P p$, 
    we let $e(x) \ast p$ denote $e(x^\frown \langle p \rangle)$. If 
    $L = \sum_{i \leq k} a_i e(x_i)$ is an element of $G$ and $p \in P$ is such 
    that $\max(x_i) \leq_P p$ for all $i \leq k$, we let $L \ast p$ denote 
    $\sum_{i \leq k} a_i(e(x_i) \ast p)$. We now recursively define, for 
    $1 \leq m < \omega$, formal expressions
    \begin{itemize}
      \item $\mc{A}_m(x) \in G_m$ for all $x \in P^{[m-1],w}$; and
      \item $\mc{C}_m(y) \in G_m$ for all $y \in P^{[m],w}$.
    \end{itemize}
    Begin by setting $\mc{A}_1(p) = 0$ for all $p \in P$. Now suppose that 
    $1 \leq m < \omega$ and $\mc{A}_m(x)$ has been defined for all 
    $x \in P^{[m-1],w}$. Then, for all $y \in P^{[m],w}$, set
    \begin{itemize}
      \item $\mc{C}_n(y) = e(y) - \sum_{i \leq n} (-1)^i \mc{A}_n(y^i)$; and
      \item $\mc{A}_{n+1}(y) = (-1)^{n+1} \mc{C}_n(y) \ast F(y)$.
    \end{itemize}
    It is not immediately obvious that this is well-defined, i.e., that we indeed have 
    $\mc{A}_m(x),\mc{C}_m(y) \in G_m$ for all $m < \omega$, $x \in P^{[m-1],w}$, 
    and $y \in P^{[m],w}$. This will follow, however, from the following subclaim, 
    whose easy proof by induction we leave to the reader.

    \begin{subclaim}
      For all $m < \omega$ and $y \in P^{[m],w}$, $\mc{C}_m(y)$ is of the form 
      \[
        \sum_{i < k} a_i e(z_i),
      \]
      where, for each $i < k$, we have $a_i \in \bb{Z}$, $z_i \in P^{[m],w}$, 
      $\min(y) \leq_P \min(z_i)$, and $\max(z_i) \leq_P F(y)$. \qed
    \end{subclaim}

    For each $m < \omega$, define a group homomorphism $d_m \colon G_{m+1} \ra G_m$ 
    by setting 
    \[
      d_m(e(y)) = \sum_{i \leq m+1} (-1)^i e(y^i)
    \]
    for all $y \in P^{[m+1],w}$ and extending linearly. For each $1 \leq m < \omega$ 
    and $y \in P^{[m],w}$, define $\mc{S}_m(y) \in G_m$ by setting 
    \[
      \mc{S}_m(y) = d_m(\mc{C}_m(y) \ast F(y)) = (-1)^{m+1} d_m(\mc{A}_{m+1}(y)).
    \]

    \begin{subclaim} \label{subclaim: formal_expression}
      For all $1 \leq m < \omega$ and all $y \in P^{[m],w}$, we have
      \[
        \mc{S}_m(y) = (-1)^{m+1} \mc{C}_m(y) + (-1)^m \sum_{\sigma \in S_{m+1}} 
        \mathrm{sgn}(\sigma) e(F^\ast(\sigma \cdot y)).
      \]
    \end{subclaim}

    \begin{proof}
      The proof is by induction on $m$. The base case of $m = 1$ is immediate:
      given $y = \langle p, q \rangle \in P^{[1],w}$, the definitions yield
      $\mc{C}_1(y) = e(y)$ and 
      \begin{align*}
        \mc{S}_1(y) &= d_1(e(p,q,F(\langle p,q\rangle))) \\
        &= e(q,F(\langle p,q\rangle)) - e(p,F(\langle p,q\rangle) + e(y) \\ 
        &= e(y) - e(F^\ast(\langle p,q \rangle)) + e(F^\ast(\langle q,p \rangle)) \\ 
        &= \mc{C}_1(y) - \sum_{\sigma \in S_2} \mathrm{sgn}(\sigma) 
        e(F^\ast(\sigma \cdot y)).
      \end{align*}
  
      Now suppose that $m > 1$ and we have established the proposition for $m-1$. 
      Begin by rewriting $\mc{S}_m(y)$ as follows, using the definition of 
      $\mc{C}_m(y)$:
      \begin{align*}
        \mc{S}_m(y) = & ~ d_m(e(y) \ast F(y)) - 
        \sum_{i \leq m} (-1)^i d_m\left(\mc{A}_m(y^i) \ast F(y)\right) \\ = & ~ 
        d_m(e(y) \ast F(y)) - \sum_{i \leq m} (-1)^i \sum_{j \leq m+1} 
        (-1)^j [\mc{A}_m(y^i) \ast F(y)]^j \\ = & ~ 
        d_m(e(y) \ast F(y)) -\sum_{i \leq m} (-1)^i \sum_{j \leq m} 
        (-1)^j [\mc{A}_m(y^i) \ast F(y)]^j \\ & ~ 
        - \sum_{i \leq m} (-1)^{m+1+i} \mc{A}_m(y^i) \\ = & ~ 
        \sum_{i \leq m}(-1)^i e(y^i \ast F(y)) - \sum_{i \leq m} (-1)^i \sum_{j \leq m} 
        (-1)^j [\mc{A}_m(y^i) \ast F(y)]^j \\ & ~ 
        + (-1)^{m+1} e(y) - \sum_{i \leq m} (-1)^{m+1+i} \mc{A}_m(y^i) \\
        \tag{$\ast$} = & ~ 
        \sum_{i \leq m}(-1)^i e(y^i \ast F(y)) - \sum_{i \leq m} (-1)^i \sum_{j \leq m} 
        (-1)^j [\mc{A}_m(y^i) \ast F(y)]^j \\ & ~ 
        + (-1)^{m+1} \mc{C}_m(y).    
      \end{align*}
      We will thus be done if we can show that line ($\ast$) above is equal to 
      \[
        (-1)^m \sum_{\sigma \in S_{m+1}} \mathrm{sgn}(\sigma) e(F^\ast(\sigma 
        \cdot y))).
      \]
      To do this, we make use of the following fact, which comes directly from 
      \cite{svhdl} and is thus presented without proof.
      \begin{fact}[{\cite[Claim 6.5]{svhdl}}]
        For all $i \leq m$, we have
        \[
          \sum_{j \leq m} (-1)^j [\mc{A}_m(y^i) \ast F(y)]^j 
          = (-1)^m \mc{S}_{m-1}(y^i) \ast F(y).
        \]
      \end{fact}
      By the above fact and the inductive hypothesis, line ($\ast$) now becomes
      \begin{align*}
       & ~ \sum_{i \leq m}(-1)^i e(y^i \ast F(y)) - \sum_{i \leq m} (-1)^{m+i} 
       \mc{S}_{m-1}(y^i) \ast F(y) \\ = & ~ 
       \sum_{i \leq m}(-1)^i e(y^i \ast F(y)) - \sum_{i \leq m} 
       (-1)^i\left(\mc{C}_{m-1}(y^i) \ast F(y)\right) \\ & ~ 
       + \sum_{i \leq m} (-1)^{i} \sum_{\tau \in S_m} 
       \mathrm{sgn}(\tau) e(F^\ast(\tau \cdot y^i)) \ast F(y) \\ = & ~ 
       \sum_{i \leq m}(-1)^i e(y^i \ast F(y)) - \sum_{i \leq m} (-1)^i
       \left(e(y^i) \ast F(y) - \sum_{j < m} (-1)^j \mc{A}_{m-1}\left((y^i)^j\right) 
       \right) \\ & ~ 
       + \sum_{i \leq m} (-1)^{i} \sum_{\tau \in S_m} \mathrm{sgn}(\tau) 
       e(F^\ast(\tau \cdot y^i)) \ast F(y) \\ = & ~ 
       \sum_{i \leq m} (-1)^i \sum_{j < m} (-1)^j \mc{A}_{m-1}\left((y^i)^j\right) 
       + \sum_{i \leq m} (-1)^i \sum_{\tau \in S_m} \mathrm{sgn}(\tau) 
       e(F^\ast(\tau \cdot y^i)) \ast F(y)
      \end{align*}
      Notice that, for all $i \leq j < m$, we have $(y^i)^j = (y^{j+1})^i$. 
      Therefore, each term of the form $\mc{A}_{m-1}((y^i)^j)$ appearing in the first 
      double sum in the last line above appears twice, with opposite signs, and the 
      entire double sum equals $0$. Therefore, line ($\ast$) reduces to
      \begin{align} \label{align: finally}
        \sum_{i \leq m} (-1)^{i} \sum_{\tau \in S_m} \mathrm{sgn}(\tau) 
         e(F^\ast(\tau \cdot y^i)) \ast F(y).
      \end{align}
      As in the proof of Claim \ref{claim: surjective}, every permutation 
      $\sigma \in S_{m+1}$ can be uniquely determined by first choosing an 
      $i \leq m$, setting $\sigma(m) = i$, and forming $\sigma \restriction m$ 
      by applying a permutation $\tau \in S_m$ to $(m+1) \setminus \{i\}$. 
      As before, the parity of such a $\sigma$ is precisely $(-1)^{m+i} 
      \mathrm{sgn}(\tau)$, and $F^\ast(\sigma \cdot y) = F^\ast(\tau \cdot y^i) 
      \ast F(y)$. It follows that line (\ref{align: finally}), and hence line 
      ($\ast$), is equal to
      \[
        (-1)^m \sum_{\sigma \in S_{m+1}} \mathrm{sgn}(\sigma) e(F^\ast(\sigma 
        \cdot y))),
      \]
      as desired. This completes the proof of the subclaim.
    \end{proof}
    We now return to constructing $b^\ast \in K_w^{n-1}(\mb{A})$ that trivializes 
    $c$. For all $x \in P^{[n-1],w}$ and $y \in P^{[n],w}$, the formal 
    expressions $\mc{A}_n(x)$, $\mc{C}_n(y)$, and $\mc{S}_n(y)$ are all of the 
    form $\sum_{i \leq k} a_i e(z_i)$, where $k < \omega$ and, for each $i \leq k$, 
    we have $a_i \in \bb{Z}$ and $z_i \in P^{[n],w}$. Let 
    $\mc{A}^\ast_n(x)$, $\mc{C}^\ast_n(y)$, and $\mc{S}_n^\ast(y)$ be the results 
    of replacing each instance of $e(z_i)$ in these expressions by $c(z_i)$. 
    Now, for each $x \in P^{[n-1],w}$, set
    \[
      b^\ast(x) = \mc{A}^\ast_n(x) + \sum_{\tau \in S_n} \mathrm{sgn}(\tau) 
      b(F^\ast(\tau \cdot x)).
    \]
    Note that this is well-defined. Indeed, for all $\tau \in S_n$, 
    $F^\ast(\tau \cdot x)$ is in $Q^{[n-1]}$, and all of its entries are 
    $\leq_P$-above $x(0)$, so $b(F^\ast(\tau \cdot x))$ is defined and can be 
    interpreted as an element of $A_{x(0)}$. Moreover, every $z \in P^{[n],w}$ 
    appearing in the formal expansion of $\mc{A}^*_n(x)$ is such that all of its entries 
    are again $\leq_P$-above $x(0)$, so $\mc{A}^*_n(x)$ can also be interpreted as 
    an element of $A_{x(0)}$.
  
    Let us now verify that $b^*$ does indeed trivialize $c$. First note that, for each 
    $y \in P^{[n],w}$, the fact that $c$ is coherent and $\mc{S}_n(y)$ is of the 
    form $d_n(w)$ for some $w \in G_{n+1}$ 
    implies that $\mc{S}^\ast_n(y) = 0$. By Subclaim \ref{subclaim: formal_expression}, 
    it follows that, for all $y \in P^{[n],w}$, we have 
    \[
      \mc{C}^\ast_n(y) = \sum_{\sigma \in S_{n+1}} \mathrm{sgn}(\sigma) c(F^\ast(\sigma 
      \cdot y)).
    \]
    Expanding $\mc{C}^\ast_n(y)$ then yields
    \[
      c(y) = \sum_{i \leq n} (-1)^i \mc{A}^*_n(y^i) + \sum_{\sigma \in S_{n+1}} 
      \mathrm{sgn}(\sigma) c(F^\ast(\sigma \cdot y)).
    \]
    For each $\sigma \in S_{n+1}$, we have $F^\ast(\sigma \cdot y) \in Q^{[n]}$. 
    Since $b$ trivializes $c \restriction Q^{[n]}$, it follows that 
    \[
      c(F^\ast(\sigma \cdot y)) = \sum_{i \leq n} (-1)^i b(F^\ast(\sigma \cdot y)^i),
    \]
    and hence 
    \begin{align} \label{align: c_line}
      c(y) = \sum_{i \leq n} (-1)^i \mc{A}^*_n(y^i) + \sum_{\sigma \in S_{n+1}} 
      \mathrm{sgn}(\sigma) \sum_{i \leq n} (-1)^i b(F^\ast(\sigma \cdot y)^i).
    \end{align}
    Temporarily fix $\sigma_0 \in S_{n+1}$ and $i < n$, and let $\sigma_1 = 
    (i,i+1) \circ \sigma_0$, where $(i,i+1)$ is the permutation that swaps 
    $i$ and $i+1$ and is the identity elsewhere. Then $\sigma_0$ and $\sigma_1$ 
    have opposite signs and $F^\ast(\sigma_0 \cdot y)^i = F^\ast(\sigma_1 \cdot 
    y)^i$. It follows that 
    \[
      \sum_{\sigma \in S_{n+1}} \mathrm{sgn}(\sigma) \sum_{i < n} (-1)^i 
      e(F^\ast(\sigma \cdot y)^i) = 0,
    \]
    and hence line (\ref{align: c_line}) becomes
    \[
      c(y) = \sum_{i \leq n} (-1)^i \mc{A}^*_n(y^i) + \sum_{\sigma \in S_{n+1}} 
      (-1)^n \mathrm{sgn}(\sigma) b(F^\ast(\sigma \cdot y)^n).
    \]
    As before, every 
    $\sigma \in S_{n+1}$ can be uniquely determined by fixing $i \leq n$ 
    such that $\sigma(i) = n$ and forming $\sigma \restriction n$ using a 
    permutation $\tau \in S_n$. For such a $\sigma$, we have 
    $\mathrm{sgn}(\sigma) = (-1)^{n+i} \mathrm{sgn}(\tau)$, and 
    $F^\ast(\sigma \cdot y)^n = F^\ast(\tau \cdot y^i)$.   
    We therefore obtain
    \begin{align*}
      c(y) & = \sum_{i \leq n} (-1)^i \mc{A}^*_n(y^i) + \sum_{i \leq n} (-1)^i 
      \sum_{\tau \in S_n} \mathrm{sgn}(\tau) b(F^\ast(\tau \cdot y^i)) \\ 
      & = \sum_{i \leq n} (-1)^i b^\ast(y^i).
    \end{align*}
    Thus, $b^\ast$ does indeed trivialize $c$, as desired.
  \end{proof}
  By claims \ref{claim: surjective} and \ref{claim: injective}, $\phi^n$ is 
  indeed an isomorphism, thus completing the proof of the theorem.
\end{proof}

\begin{remark} \label{remark: injective_mitchell}
  In Theorem \ref{theorem: injective_mitchell}, if $P$ were also a 
  directed set and not just a directed quasi-order, then the proof works equally well 
  with $\mathrm{H}^n(K(\mb{A}))$ in place of $\mathrm{H}^n(K_w(\mb{A}))$. In particular, 
  we have shown that, if $P$ is a directed set, $P'$ is a cofinal subset of $P$ 
  (with the ordering induced by $P$), and $\mb{A} \in \mathrm{Mod}^{P^{\mathrm{op}}}$, 
  then $\operatorname{lim}^n \mb{A} \cong \operatorname{lim}^n \mb{A} \restriction P'$ 
  for all $n < \omega$.
\end{remark}

We can now easily prove Mitchell's cofinality theorem in its full generality.

\begin{proof}[Proof of Fact \ref{fact: mitchell}]
  We are given directed sets $P$ and $Q$, a cofinal order-preserving 
  map $g : Q \ra P$, and $\mb{A} \in \mathrm{Mod}^{P^{\mathrm{op}}}$. 
  Let $P'$ be the range of $g$. Then $P'$ is a cofinal subset of $P$, so, by 
  Theorem \ref{theorem: injective_mitchell} and Remark \ref{remark: injective_mitchell}, we have 
  $\operatorname{lim}^n \mb{A} \cong \operatorname{lim}^n \mb{A} \restriction P'$.
  Define a directed quasi-order $(S, \leq_S)$ by letting $S = Q$ and, for
  $q_0,q_1 \in Q$, setting $q_0 \leq_S q_1$ if and only if 
  $g(q_0) \leq_P g(q_1)$. The map $g$ is still order-preserving and cofinal 
  when viewed as a map from $(S,\leq_S)$ to $(P,\leq_P)$, so we can interpret $g^\ast(\mb{A})$ as 
  an element of $\mathrm{Mod}^{S^{\mathrm{op}}}$; to avoid confusion, denote 
  this interpretation of $g^\ast(\mb{A})$ as $g^\ast_S(\mb{A})$. 
  Let $\iota : Q \ra S$ be the inclusion map. Then $\iota^\ast(g^\ast_S(\mb{A})) 
  = g^\ast(\mb{A})$, so Theorem \ref{theorem: injective_mitchell} implies that 
  \[
    \operatorname{lim}^n g^\ast(\mb{A}) \cong \mathrm{H}^n(K_w(g^\ast_S(\mb{A}))).
  \] 
  For each $p \in P'$, choose $q_p \in Q$ such that $g(q_p) = p$, and let 
  $P'' = \{q_p \mid p \in P'\}$. Order $P''$ by setting $q_{p_0} \leq q_{p_1}$ 
  if and only if $p_0 \leq_P p_1$. Then $P'' \cong P'$ is a $\leq_S$-cofinal subset of $S$, 
  and $g^\ast_S(\mb{A}) \restriction P'' \cong \mb{A} \restriction P'$. Another 
  application of Theorem \ref{theorem: injective_mitchell} then yields
  \[
    \mathrm{H}^n(K_w(g^\ast_S(\mb{A}))) \cong \operatorname{lim}^n \mb{A} 
    \restriction P'.
  \]
  Putting all of these isomorphisms together yields
  \[
    \operatorname{lim}^n g^\ast(\mb{A}) \cong \operatorname{lim}^n \mb{A},
  \]
  as desired.
\end{proof}

Our proof of Theorem \ref{theorem: injective_mitchell} and Fact \ref{fact: mitchell} 
in fact gives us a quite concrete isomorphism witnessing Fact \ref{fact: mitchell}. 
Let $P$, $Q$, $g$, and $A$ be as in the statement of Fact \ref{fact: mitchell}, 
let $S$ be the quasi-order isolated in the proof of Fact \ref{fact: mitchell}, and 
let $P'$ and $P''$ be as in that proof, as well. By Theorem \ref{theorem: injective_mitchell}, 
for each $n < \omega$, the isomorphism maps from $\mathrm{H}^n(K_w(g^\ast_S(\mb{A})))$ 
to $\operatorname{lim}^n \mb{A} \restriction P'$ and to $\operatorname{lim}^n g^\ast(A)$ 
are given by restricting coherent families in $K^n_w(g^\ast_S(\mb{A}))$ to 
$(P'')^{[n]}$ and $Q^{[n]}$, respectively. It follows that the isomorphism 
map from $\operatorname{lim}^n \mb{A}$ to $\operatorname{lim}^n g^\ast(\mb{A})$ 
can be formed through the following steps:
\begin{itemize}
    \item start with a coherent $c \in K^n(\mb{A})$ and restrict it to 
    $P'$;
    \item then construct a coherent $c^\ast \in K^n_w(g^\ast_S(\mb{A})$ 
    whose restriction to $P''$ is isomorphic, via the isomoprhism 
    $g^\ast_S(\mb{A}) \restriction (P'')^{[n]} \cong \mb{A} \restriction (P')^{[n]}$, 
    to $c \restriction P'$;
    \item restrict $c^\ast$ to $Q^{[n]}$, and send $[c]$ to 
    $[c^\ast \restriction Q^{[n]}]$.
\end{itemize}
The following definition gives a canonical way of realizing this isomorphism.

\begin{definition} \label{definition: concrete_mitchell}
  Suppose that $P$ and $Q$ are directed sets, $g:Q \ra P$ is an order-preserving cofinal 
  map, and $\mb{A} \in \mathrm{Mod}^{P^{\mathrm{op}}}$. Given $n < \omega$ and a coherent 
  $c \in K^n(\mb{A})$, define $c_g \in K^n(g^\ast(\mb{A}))$ as follows: for all 
  $x \in Q^{[n]}$, let $g \cdot x = \langle g(x(i)) \mid i \leq n \rangle$, and let 
  \[
    c_g(x) = \begin{cases}
      c(g \cdot x) & \text{if } g \cdot x \in P^{[n]}; \\ 
      0 & \text{otherwise}.
    \end{cases}
  \]
  Then define a map $g^{A,n} : \operatorname{lim}^n \mb{A} \ra \operatorname{lim}^n 
  g^\ast(\mb{A})$ by setting, for all coherent $c \in K^n(\mb{A})$, 
  $g^{A,n}([c]) = [c_g]$.
\end{definition}

The previous discussion then yields the following corollary.

\begin{corollary} \label{corollary: concrete_mitchell}
  Suppose that $P$ and $Q$ are directed sets, $g:Q \ra P$ is an order-preserving cofinal 
  map, and $\mb{A} \in \mathrm{Mod}^{P^{\mathrm{op}}}$. For all $n < \omega$, 
  \[
    g^{A,n} : \operatorname{lim}^n \mb{A} \ra \operatorname{lim}^n g^\ast(\mb{A})
  \]
  is a (well-defined) module isomorphism.
\end{corollary}

To finish this section, we discuss restrictions of inverse systems to 
directed, but not necessarily cofinal, subsets of their indexing sets.
Let $P$ be a directed set, $P'$ a directed subset of $P$, and $\mb{A} \in 
\mathrm{Mod}^{P^{\mathrm{op}}}$. Then the restricted system $\mb{A} \restriction P' 
\in \mathrm{Mod}^{(P')^{\mathrm{op}}}$ is defined in the natural way, i.e.,
\[
  \mb{A} \restriction P' = \langle A_u, \pi^A_{uv} \mid u,v \in P', ~ u \leq v \rangle.
\]
The restriction operation yields a natural homomorphism
\[
  \pi^A_{P'P} : \operatorname{lim} \mb{A} \ra \operatorname{lim} \mb{A} \restriction P'.
\]
More generally, we get homomorphisms
\[
  \pi^{A,n}_{P'P} : \operatorname{lim}^n \mb{A} \ra \operatorname{lim}^n 
  \mb{A} \restriction P'
\]
defined as follows. First, given an $(n+1)$-family $c$ from $\mb{A}$, the restriction 
$c \restriction (P')^{[n]}$ is an $(n+1)$-family from $\mb{A} \restriction P'$. If 
$c$ is a coherent $(n+1)$-family from $\mb{A}$, then we let $[c]$ denote the equivalence 
class of $c$ in $\mathrm{H}^n K(\mb{A})$. Set $\pi^{A,n}_{P'P}([c]) = [c \restriction 
(P')^{[n]}]$, i.e., the equivalence class of $[c \restriction (P')^{[n+1]}]$ 
in $\mathrm{H}^n K(\mb{A} \restriction P')$. We leave it to the reader to verify that 
$\pi^{A,n}_{P'P}$ is a well-defined module homomorphism. Our proof of Mitchell's 
cofinality theorem (and Remark \ref{remark: injective_mitchell}) yields the 
following corollary:

\begin{corollary} \label{cor: cofinal_iso}
  Suppose that $n < \omega$, $P$ is a directed set, $P'$ is a cofinal subset 
  of $P$, and $\mb{A} \in \mathrm{Mod}^{P^{\mathrm{op}}}$. Then:
  \begin{enumerate}
    \item For every coherent $c \in K^n(\mb{A} \restriction P')$, there is a 
    coherent $c' \in K^n(\mb{A})$ such that $c' \restriction [P']^n = c$; and
    \item For every coherent $c \in K^n(\mb{A})$, if $c \restriction [P']^n$ 
    is trivial, then $c$ is trivial.
  \end{enumerate}
  In particular, $\pi^{A,n}_{P'P}$ is an isomorphism.
\end{corollary}

\section{The Mittag-Leffler condition} \label{Section: Mittag-Leffler}

We begin this section with the following theorem of Goblot, also stated in 
the introduction.

\begin{fact}[Goblot, \cite{goblot}] \label{fact: goblot}
  Suppose that $n < \omega$ and $P$ is a directed set with $\cf(P) \leq \aleph_n$. 
  Then, for every $\mb{A} \in \mathsf{Mod}^{P^{\mathrm{op}}}$, we have 
  $\operatorname{lim}^{n+2} \mb{A} = 0$.
\end{fact}

Let us now recall the classical Mittag-Leffler condition.

\begin{definition}
  Suppose that $P$ is a directed set and $\mb{A} \in \mathsf{Mod}^{P^{\mathrm{op}}}$. 
  We say that $\mb{A}$ satisfies the \emph{Mittag-Leffler condition} 
  ($\mathsf{ML}$), if, for all $p \in P$, there is $q \geq p$ such that, for all 
  $r \geq q$, we have
  \[
    \pi^A_{pr}[A_r] = \pi^A_{pq}[A_q].
  \] 
\end{definition}

Note that any inverse system, all of whose transition maps are surjective, 
satisfies $\mathsf{ML}$. Also, by a routine adaptation of the proof of Goblot's 
theorem, if an inverse system satisfies $\mathsf{ML}$, then Goblot's theorem can be 
improved by one dimension.

\begin{fact} \label{ml_fact}
  Suppose that $n < \omega$, $P$ is a directed set with $\cf(P) \leq \aleph_n$, 
  and $\mb{A} \in \mathsf{Mod}^{P^{\mathrm{op}}}$ satisfies $\mathsf{ML}$. Then 
  $\operatorname{lim}^{n+1} \mb{A} = 0$.
\end{fact}

In particular, if $\mb{A}$ is an inverse sequence (i.e., $\mb{A} \in 
\mathsf{Mod}^{\omega^{\mathrm{op}}}$) and $\mb{A}$ satisfies $\mathsf{ML}$, 
then $\operatorname{lim}^n \mb{A} = 0$ 
for all $n \geq 1$. The following standard example shows that this is, however, not a 
\emph{necessary} condition for the vanishing of all derived limits.

\begin{example}
  Let $P = (\omega, \leq)$, and let $\mb{A} \in \mathsf{Ab}^{P^{\mathrm{op}}}$ be 
  defined by letting $A_n = \prod_{[n,\omega)} \bb{Z}$ for all $n < \omega$. For all 
  $m \leq n < \omega$, define $\pi^A_{mn}:A_n \ra A_m$ as follows: given 
  $x \in A_n$, define $\pi^A_{mn} = y \in A_m$ by letting $y \restriction [n,\omega) 
  = x$ and $y \restriction [m,n) = 0$. Then it is readily verified that 
  $\mb{A}$ does not satisfy $\mathsf{ML}$. However, we do have 
  $\operatorname{lim}^1 \mb{A} = 0$. One way to see this is the following. 
  Define inverse systems $\mb{B}, \mb{C} \in \mathsf{Ab}^{P^{\mathrm{op}}}$ 
  by setting, for all $n < \omega$, $B_n = \prod_\omega \bb{Z}$ and 
  $C_n = \prod_n \bb{Z}$. For $m < n < \omega$, let $\pi^B_{mn}$ be the identity 
  map and let $\pi^C_{mn}$ be the projection map (i.e., the map that takes 
  $x \in \prod_n \bb{Z}$ to $x \restriction m$). Then we get a short exact sequence 
  \[
    \mb{0} \ra \mb{A} \ra \mb{B} \ra \mb{C} \ra \mb{0}
  \]
  in $\mathsf{Ab}^{P^{\mathrm{op}}}$, where, for each $n < \omega$, the map 
  from $A_n$ to $B_n$ is $\pi^A_{0,n}$, and the map from $B_n$ to $C_n$ is 
  the restriction map. The induced map $\operatorname{lim} \mb{B} 
  \ra \operatorname{lim} \mb{C}$ can be readily verified to be surjective. 
  Since $\mb{B}$ is a constant system, all of its nonzero derived limits vanish.
  Therefore, the long exact sequence obtained from applying the inverse limit functor 
  to the short exact sequence above begins as follows:
  \[
    0 \ra \operatorname{lim} \mb{A} \ra \operatorname{lim} \mb{B} \ra 
    \operatorname{lim} \mb{C} \ra \operatorname{lim}^1 \mb{A} \ra 
    \operatorname{lim}^1 \mb{B} = 0.
  \]
  But then the surjectivity of the map $\operatorname{lim} \mb{B} \ra 
  \operatorname{lim} \mb{C}$ implies that $\operatorname{lim}^1 \mb{A} = 0$, 
  as desired.
\end{example}

However, we do have two partial converses to Fact \ref{ml_fact} in the case 
of inverse sequences. The first is due to Gray \cite{gray}. Gray explicitly 
proves the result only for countable abelian groups, but the same proof works 
more generally for modules of cardinality strictly less than $2^{\aleph_0}$, as 
stated here.

\begin{fact}[Gray, \cite{gray}]
  Suppose that $\mb{A}$ is an inverse sequence of $R$-modules, 
  $\operatorname{lim}^1 \mb{A} = 0$,  
  and $|A_n| < 2^{\aleph_0}$ for all $n < \omega$. Then $\mb{A}$ satisfies $\mathsf{ML}$.
\end{fact}

The second partial converse, already mentioned in the introduction, 
provides one of the primary motivations for this paper.
In what follows, and for the remainder of the paper, if $P$ is a directed set, 
$\mb{A} \in \mathsf{Mod}^{P^{\mathrm{op}}}$, and $E$ is a left $R$-module, then 
$\mb{A} \otimes E$ denotes the inverse system 
$\mb{B} \in \mathsf{Mod}^{P^{\mathrm{op}}}$ such that
\begin{itemize}
  \item for all $p \in P$, $B_p = A_p \otimes E$;
  \item for all $p \leq_P q$, $\pi^B_{pq}: A_q \otimes E \ra A_p \otimes E$ 
  is the map that sends each $a \otimes e \in A_q \otimes E$ to $\pi^A_{pq}(a) 
  \otimes e$.
\end{itemize}

\begin{fact}[Emmanouil, \cite{emmanouil}] \label{emmanouil_fact}
  Suppose that $\mb{A}$ is an inverse sequence of $R$-modules. Then the following 
  are equivalent:
  \begin{enumerate}
    \item $\mb{A}$ satisfies $\mathsf{ML}$;
    \item $\operatorname{lim}^1 \mb{A} \otimes E = 0$ for every left $R$-module $E$;
    \item $\operatorname{lim}^1 \mb{A} \otimes E = 0$, where $E$ is the free 
    left $R$-module of rank $\aleph_0$.
  \end{enumerate}
\end{fact}

In the next section of the paper, we look for analogues of Fact 
\ref{emmanouil_fact} for systems indexed by directed sets with cofinality 
$\aleph_n$ for some $0 < n < \omega$. For $n = 1$, for example, we would 
like to identify a natural condition $(\ast)$ that can hold of inverse systems 
such that, for every directed set $P$ of cofinality $\aleph_1$ and every 
$\mb{A} \in \mathsf{Mod}^{P^{\mathrm{op}}}$, the following are equivalent:
\begin{enumerate}
  \item $\mb{A}$ satisfies $(\ast)$;
  \item $\operatorname{lim}^2 \mb{A} \otimes E = 0$ for every left $R$-module $E$;
  \item $\operatorname{lim}^2 \mb{A} \otimes E = 0$, where $E$ is the 
  free left $R$-module of rank $\aleph_1$.
\end{enumerate}
One difficulty here lies in the fact that, unlike directed sets with countable 
cofinality, directed sets with \emph{uncountable} cofinality need not have a 
linearly ordered cofinal subset. To end this section, we give a simple example to 
illustrate that we cannot take $(\ast)$ to be $\mathsf{ML}$ if we want to 
consider inverse systems indexed by, say, the directed set $\omega \times \omega_1$.

\begin{example}
  Let $P = \omega \times \omega_1$ (in particular, if $p = (p_0, p_1), q = (q_0, q_1) 
  \in \omega \times \omega_1$, then $p \leq q$ iff $p_0 \leq q_0$ and $p_1 \leq q_1$).
  Define $\mb{A} \in \mathsf{Ab}^{P^{\mathrm{op}}}$ as follows:
  \begin{itemize}
    \item for all $p \in P$, let $A_p = \bb{Z}$;
    \item for all $p \leq q$ in $P$, let $\pi^A_{pq}:\bb{Z} \ra \bb{Z}$ be 
    multiplication by $2^{q_0 - p_0}$.
  \end{itemize}
  It is easily checked that $\mb{A}$ does not satisfy $\mathsf{ML}$. However, we 
  claim that $\operatorname{lim}^2 \mb{A} \otimes E = 0$ for every left 
  $R$-module $E$. To see this, define an inverse sequence of abelian groups 
  $\mb{B}$ as follows:
  \begin{itemize}
    \item for all $n < \omega$, let $B_n = \bb{Z}$;
    \item for all $m < n < \omega$, let $\pi^B_{mn}:\bb{Z} \ra \bb{Z}$ be multiplication 
    by $2^{n-m}$.
  \end{itemize}
  Also, define a map $g:P \ra \omega$ by setting 
  $g(p_0, p_1) = p_0$ for all $(p_0, p_1) \in P$.
  Then $g$ is an order-preserving cofinal map and, for every left $R$-module $E$, 
  we have $\mb{A} \otimes E = g^*(\mb{B} \otimes E)$. Therefore, by Fact 
  \ref{fact: mitchell}, we have $\operatorname{lim}^2 \mb{A} \otimes E \cong 
  \operatorname{lim}^2 \mb{B} \otimes E$. However, by Fact \ref{fact: goblot}, 
  we have $\operatorname{lim}^2 \mb{B} \otimes E = 0$, and hence 
  $\operatorname{lim}^2 \mb{A} \otimes E = 0$, as well.
\end{example}

\section{Generalized Mittag-Leffler conditions} \label{section: gml}

In this section, we introduce our generalizations of the classical Mittag-Leffler 
condition and prove Theorem A. We begin by making the following definitions. 
In what follows, if we say that $P \subseteq Q$ are directed sets, then it 
is implicit that $\leq_P = \leq_Q \restriction P^2$.

\begin{definition}
  Suppose that $P_0 \subseteq P_1$ are two directed sets and 
  $\mb{A} \in \mathrm{Mod}^{P_1^{\mathrm{op}}}$. Let $P_0 \hat{\times} P_1$ denote 
  the set of all $(p,q) \in P_0 \times P_1$ such that $p \leq q$, ordered coordinatewise, 
  i.e., $(p_0,q_0) \leq_{P_0 \hat{\times} P_1} (p_1,q_1)$ if and only if 
  $p_0 \leq p_1$ and $q_0 \leq q_1$. We now define three related inverse systems 
  indexed by $P_0 \hat{\times} P_1$:
  \begin{itemize}
    \item $\mb{A}_{P_0,P_1} = \langle B_r, \pi_{rs} \mid r,s \in P_0 \hat{\times} P_1, 
    ~ r \leq s \rangle$ is defined by setting $B_{(p,q)} = A_p$ for all $(p,q) \in 
    P_0 \hat{\times} P_1$. Given $r = (p_r,q_r) \leq s = (p_s,q_s)$, 
    let $\pi_{rs} = \pi^A_{p_rp_s}$.
    \item $\mb{A}^{P_0,P_1} = \langle B_r, \pi_{rs} \mid r,s \in P_0 \hat{\times} P_1, 
    ~ r \leq s \rangle$ is defined by setting $B_{(p,q)} = A_q$ for all 
    $(p,q) \in P_0 \hat{\times} P_1$. Given $r = (p_r,q_r) \leq s = (p_s,q_s)$, 
    let $\pi_{rs} = \pi^A_{q_rq_s}$.
    \item $\mb{A}[P_0/P_1] = \langle B_r, \pi_{rs} \mid r, s \in P_0 \hat{\times} 
    P_1, ~ r \leq s \rangle$ is defined by setting 
    \[
      B_{(p,q)} = \frac{A_p}{\pi^A_{pq}[A_q]}
    \]
    for all $(p,q) \in P_0 \hat{\times} P_1$. Given $r = (p_r,q_r) \leq s = (p_s,q_s)$, 
    define $\pi_{rs}$ by letting, for all $x \in A_{p_s}$, $\pi_{rs}([x]) =
    [\pi^A_{p_s,p_r}(x)]$.
  \end{itemize}    
\end{definition}

These three inverse systems fit naturally into a short exact sequence
\begin{align} \label{align: quotient_exact_sequence}
  \mathbf{0} \ra \mathbf{A}^{P_0,P_1} \xrightarrow{\mb{f}} \mathbf{A}_{P_0,P_1} 
  \xrightarrow{\mb{g}} \mathbf{A}[P_0/P_1] \ra \mathbf{0},
\end{align}
with level morphisms $\mb{f}$ and $\mb{g}$ defined as follows: given 
$(p,q) \in P_0 \hat{\times} P_1$, $x \in A_q$, and $y \in A_p$, set 
$f_{(p,q)}(x) = \pi^A_{pq}(x)$ and $g_{(p,q)}(y) = [y]$.

Given directed sets $P_0 \subseteq P_1$, the two projection maps 
$e_0:P_0 \hat{\times} P_1 \ra P_0$ and $e_1:P_0 \hat{\times} P_1 \ra P_1$ are 
order-preserving cofinal maps to $P_0$ and $P_1$, respectively. Now suppose 
that $\mb{A} \in \mathrm{Mod}^{P_1^{\mathrm{op}}}$. By Fact \ref{fact: mitchell}, 
and as described in Corollary \ref{corollary: concrete_mitchell}, 
for all $n < \omega$, these projections induce isomorphisms $e_0^{A,n} : \operatorname{lim}^n 
(\mb{A} \restriction P_0) \ra \operatorname{lim}^n \mb{A}_{P_0,P_1}$ and 
$e_1^{A,n} : \operatorname{lim}^n \mb{A} \ra \operatorname{lim}^n \mb{A}^{P_0,P_1}$.
Moreover, we obtain maps
\[
  \operatorname{lim}^n \mb{f} : \operatorname{lim}^n \mb{A}^{P_0,P_1} 
  \ra \operatorname{lim}^n \mb{A}_{P_0,P_1},
\]
as defined at the end of Section \ref{section: inverse_systems}
as well as the previously encountered ``restriction" maps defined at the end 
of Section \ref{section: mitchell}:
\[
  \pi^{A,n}_{P_0,P_1} : \operatorname{lim}^n \mb{A} \ra 
  \operatorname{lim}^n \mb{A} \restriction P_0.
\]
Using the concrete characterizations of these maps, it is easily verified that 
the diagram
 \[
    \begin{tikzcd}
      \operatorname{lim}^n \mb{A} \arrow{r}{\pi^{A,n}_{P_0,P_1}} 
      \arrow[swap]{d}{e^{A.n}_1} & 
      \operatorname{lim}^n \mb{A} \restriction P_0 
      \arrow{d}{e^{A,n}_0} \\ 
      \operatorname{lim}^n \mb{A}^{P_0,P_1}
      \arrow{r}{\operatorname{lim}^n \mb{f}} & \operatorname{lim}^n 
      \mb{A}_{P_0,P_1}
    \end{tikzcd}
  \]
  is commutative. In particular, for all $n < \omega$, we see that
  $\pi^{A,n}_{P_0,P_1}$ is surjective if and only if 
  $\operatorname{lim}^n \mb{f}$ is surjective.

\begin{lemma} \label{lemma: ml_equiv}
  Suppose that $n < \omega$, $P_0 \subseteq P_1$ are directed sets, each 
  of cofinality $\aleph_n$, and $\mb{A} \in \mathrm{Mod}^{P_1^{\mathrm{op}}}$.
  Then the following are equivalent:
  \begin{enumerate}[label=(\alph*)]
    \item $\operatorname{lim}^{n+1} \mb{A}[P_0/P_1] = 0$;
    \item $\pi^{A,n+1}_{P_0,P_1} : \operatorname{lim}^{n+1} \mb{A} \ra 
    \operatorname{lim}^{n+1} \mb{A} \restriction P_0$ is surjective.
  \end{enumerate}
\end{lemma}

\begin{proof}
  Let the short exact sequence 
  \[
    \mathbf{0} \ra \mathbf{A}^{P_0,P_1} \xrightarrow{\mb{f}} \mathbf{A}_{P_0,P_1} 
    \xrightarrow{\mb{g}} \mathbf{A}[P_0/P_1] \ra \mathbf{0}
  \]
  be as in line (\ref{align: quotient_exact_sequence}) above. Since 
  $\cf(P_0 \hat{\times} P_1) = \aleph_n$, Fact \ref{fact: goblot} implies that 
  $\operatorname{lim}^{n+2} \mb{A}^{P_0,P_1} = 0$. Therefore, the following is 
  a portion of the long exact sequence resulting from applying $\operatorname{lim}$ 
  to the short exact sequence in (\ref{align: quotient_exact_sequence}):
  \[
    \cdots \ra \operatorname{lim}^{n+1} \mb{A}^{P_0,P_1} 
    \xrightarrow{\operatorname{lim}^{n+1} \mb{f}} 
    \operatorname{lim}^{n+1} \mb{A}_{P_0,P_1} 
    \xrightarrow{\operatorname{lim}^{n+1} \mb{g}} 
    \operatorname{lim}^{n+1} \mb{A}[P_0/P_1] \ra 0.
  \]
  It follows from the exactness of this sequence that 
  $\operatorname{lim}^{n+1} \mb{A}[P_0/P_1] = 0$ if and only if 
  $\operatorname{lim}^{n+1} \mb{f}$ is surjective, which, as noted immediately before 
  this lemma, is equivalent to the assertion that 
  $\pi^{A,n+1}_{P_0,P_1}$ is surjective, thus finishing the proof.
\end{proof}

\begin{proposition} \label{prop: extension_surjective}
  Suppose that $n$ is a positive integer, $P' \subseteq P$ are directed sets, and 
  $\mb{A} \in \mathrm{Mod}^{P^{\mathrm{op}}}$. Then the following are equivalent:
  \begin{enumerate}
    \item $\pi^{A,n}_{P',P} : \operatorname{lim}^n \mb{A} \ra 
    \operatorname{lim}^n \mb{A} \restriction P'$ is surjective;
    \item every coherent $c' \in K^n(\mb{A} \restriction P')$ has a coherent extension 
    $c \in K^n(\mb{A})$.
  \end{enumerate}
\end{proposition}

\begin{proof}
  The direction (2) $\Rightarrow$ (1) is immediate, since, if $c' \in K^n(\mb{A} \restriction P')$ 
  is coherent and $c \in K^n(\mb{A})$ is a coherent extension of 
  $c'$, then $\pi^{A,n}_{P',P}([c]) = [c']$.
  
  To prove (1) $\Rightarrow$ (2), suppose that $\pi^{A,n}_{P',P}$ is surjective, and fix 
  a coherent $c' \in K^n(\mb{A} \restriction P')$. Since $\pi^{A,n}_{P',P}$ is surjective, 
  we can find a coherent $d \in K^n(\mb{A})$ such that 
  $\pi^{A,n}_{P',P}([d]) = [c']$. Letting $d' = d \restriction (P')^{[n]}$, this amounts to 
  the assertion that the coherent $(n+1)$-family $c' - d' \in K^n(\mb{A} \restriction P')$ 
  is trivial. Let $b' \in K^{n-1}(\mb{A} \restriction P')$ trivialize $c' - d'$.
  
  Let $P^\ast = P' \cup \{p \in P \mid \not\exists q \in P' ~ p \leq q\}$. 
  We first define a coherent $c^* \in K^n(\mb{A} \restriction P^\ast)$ that extends $c'$. 
  Note that, for all $x \in (P^\ast)^{[n]}$, there is $k_x \leq n+1$ such that 
  $x(j) \in P'$ for all $j < k_x$ and $x(j) \notin P'$ for all $j \in [k_x,n+1)$. 
  If $k_x = n+1$, then we must set $c^*(x) = c(x)$. If $k_x = n$, then $x$ is of the form 
  $x'^\frown \langle q \rangle$, 
  where $q \in P \setminus P'$. In this case, set
  \[
    c^*(x) = (-1)^n(b'(x') + d(x)).
  \]
  Finally, if $k_x < n$, then simply set $w^*(x) = (-1)^n d(x)$. 
  
  It is evident from the construction that $c^\ast$ extends $c'$. Let us verify that 
  $c^*$ is coherent. To this end, fix $y \in (P^\ast)^{[n+1]}$, and define $k_y \leq n+2$ as 
  above. If $k_y = n+2$, then we have
  \[
    \sum_{i \leq n+1} (-1)^i c^\ast(y^i) = \sum_{i \leq n+1} (-1)^i c'(y^i) = 0,
  \]
  by the coherence of $c$. Suppose next that $k_y = n+1$, in which case $y$ is of the 
  form $x^\frown \langle q \rangle$, where $x \in (P')^{[n]}$ and $v \in P' \setminus P$. 
  Then
  \begin{align*}
    \sum_{i \leq n+1} (-1)^i c^\ast(y^i) &= (-1)^{n+1} c(x) + \sum_{i \leq n}(-1)^i(-1)^n(b'(x^i) 
    + d(x^i{}^\frown \langle q \rangle)) \\ 
    &= (-1)^{n+1}c'(x) + (-1)^n(c'(x) - d'(x)) + (-1)^n d(x) \\ 
    &= 0,
  \end{align*}
  where the passage from the first line to the second follows from the coherence of 
  $d$ and the fact that $b'$ trivializes $c' - d'$.
  
  If $k_y = n$, then $y$ is of the form $x^\frown \langle p,q \rangle$, where $x \in 
  (P')^{[n-1]}$ and $p,q \in P \setminus P'$. Then, in the expansion of 
  \[
    \sum_{i \leq n+1} (-1)^i c^\ast(y^i),
  \]
  we have $c^\ast(y^n) = (-1)^n(b'(x) + d(x^\frown \langle q \rangle)$ and 
  $c^\ast(y^{n+1}) = (-1)^n(b'(x) + d(x^\frown \langle p \rangle)$. The two terms of the 
  form ``$b'(x)$'' cancel, and we are left with 
  \begin{align} \label{coh_eqn}
    \sum_{i < n+2} (-1)^i c^\ast(y^i) = (-1)^n \sum_{i < n+1}(-1)^i d(y^i),
  \end{align}
  which equals $0$ by the coherence of $d$. Finally, if $k_y < n$, then we immediately 
  obtain equation (\ref{coh_eqn}), thus establishing the coherence of $c^\ast$.
  
  Note that $P^\ast$ is cofinal in $P$. We can therefore apply Corollary \ref{cor: cofinal_iso}
  to find a coherent $c \in K^n(\mb{A})$ extending $c^\ast$, witnessing 
  this instance of clause (2).
\end{proof}

We now isolate our generalization of the classical Mittag-Leffler condition.

\begin{definition}
  For $n < \omega$, we define the \emph{$n^{\mathrm{th}}$ generalized 
  Mittag-Leffler condition} ($\mathsf{gML}_n$) as follows. Let $P$ be a directed 
  set and $\mb{A} \in \mathrm{Mod}^{P^{\mathrm{op}}}$. 
  \begin{itemize}
    \item We say that $\mb{A}$ satisfies $\mathsf{gML}_0$ if it satisfies the classical 
    Mittag-Leffler condition.
    \item For all $n < \omega$, we say that $\mb{A}$ satisfies $\mathsf{gML}_{n+1}$ if 
    either
    \begin{itemize}
      \item $\cf(P) < \aleph_{n+1}$; or
      \item there is a club $C \subseteq \power_{\aleph_{n+1}}(P)$ such that, for all 
      $X \subseteq Y$, both in $C$, the quotient system 
      $\mb{A}[X/Y]$ satisfies $\mathsf{gML}_n$.
    \end{itemize}
  \end{itemize}
\end{definition}

In forthcoming arguments, it will be useful to recall a characterization of 
club subsets of $\power_\kappa (X)$ due to Menas.

\begin{definition} \label{def: c_f}
  Suppose that $X$ is a set and $\kappa \leq |X|$ is a regular uncountable cardinal. 
  Given a function 
  $f \colon [X]^2 \ra \power_\kappa(X)$, let $C(f)$ be the collection of elements of 
  $\power_\kappa(X)$ that are closed under $f$, i.e.,
  \[
    C(f) = \{Y \in \power_\kappa(X) \mid \forall x \in [Y]^2 ~ [f(x) \subseteq Y]\}.
  \]
\end{definition}

Note that the set $C(f)$ in Definition \ref{def: c_f} is a club in $\power_\kappa(X)$. 

\begin{fact}[Menas, {\cite[Theorem 1.5]{menas}}] \label{fact: menas}
  Suppose that $X$ is a set, $\kappa \leq |X|$ is a regular uncountable cardinal, and 
  $C \subseteq \power_\kappa(X)$ is a club. Then there exists a function 
  $f\colon [X]^2 \ra \power_\kappa(X)$ such that $C(f) \subseteq C$.
\end{fact}

We now establish some basic facts concerning the robustness of the principles 
$\mathsf{gML}_n$.

\begin{proposition}
  Suppose that $n < \omega$, $P$ is a directed set, $P'$ is a cofinal subset of 
  $P$, and $\mb{A} \in \mathrm{Mod}^{P^{\mathrm{op}}}$. Then $\mb{A}$ satisfies 
  $\mathsf{gML}_n$ if and only if $\mb{A} \restriction P'$ satisfies 
  $\mathsf{gML}_n$.
\end{proposition}

\begin{proof}
  The proof is by induction on $n$. For $n = 0$, recall that $\mathsf{gML}_0$ is the 
  classical Mittag-Leffler condition, in which case the conclusion follows immediately 
  from the definition. Now suppose that $n > 0$ and we have established the proposition 
  for $n - 1$. If $\cf(P) < \aleph_n$, then both $\mb{A}$ and $\mb{A} \restriction P'$ 
  satisfy $\mathsf{gML}_n$, so assume that $\cf(P) \geq \aleph_n$. 
  
  For the forward direction, suppose that $\mb{A}$ satisfies $\mathsf{gML}_n$, and 
  fix a club $C \subseteq \power_{\aleph_n}(P)$ witnessing this. By thinning out 
  $C$ if necessary and invoking Fact \ref{fact: menas}, we can assume that
  \begin{itemize}
    \item for all $X \in C$, $X$ and $X \cap P'$ are both directed;
    \item for all $X \in C$, $X \cap P'$ is cofinal in $X$;
    \item there exists a function $f:[P]^2 \ra \power_{\aleph_n}(P)$ such that 
    $C = C(f)$.
  \end{itemize}
  Let $C' = \{X \cap P' \mid X \in C\}$. Then $C'$ is club in $\power_{\aleph_n}(P')$. 
  Fix $X' \subseteq Y'$, both in $C'$, and let $X$ and $Y$ be the closures of 
  $X'$ and $Y'$, respectively, under $f$. Then $X \subseteq Y$ are both in $C$, 
  $X \cap P' = X'$, and $Y \cap P' = Y'$. It follows immediately from the definitions that 
  \[
    (\mb{A} \restriction P')[X'/Y'] \cong (\mb{A}[X/Y]) \restriction (X' \hat{\times} Y'),
  \]
  and that $X' \hat{\times} Y'$ is cofinal in $X \hat{\times} Y$. By our choice of $C$, 
  we know that $\mb{A}[X/Y]$ satisfies $\mathsf{gML}_{n-1}$, and hence, by the inductive 
  hypothesis, $(\mb{A}[X/Y]) \restriction (X' \hat{\times} Y')$ also satisfies 
  $\mathsf{gML}_{n-1}$. Therefore, $C'$ witnesses that $\mb{A} \restriction P'$ 
  satisfies $\mathsf{gML}_n$.
  
  The other direction is similar and left to the reader.
\end{proof}

\begin{proposition} \label{prop: tensor}
  Suppose that $n < \omega$, $P$ is a directed set, $\mb{A} \in \mathrm{Mod}^{P^{\mathrm{op}}}$, 
  and $\mb{A}$ satisfies $\mathsf{gML}_n$. Then, for every left $R$-module $E$, 
  $\mb{A} \otimes E$ satisfies $\mathsf{gML}_n$.
\end{proposition}

\begin{proof}
  The proof is by induction on $n$. The case $n = 0 $ is immediate from the definitions, 
  as noted in \cite{emmanouil}. Now suppose that $n > 0$ and we have established the proposition for 
  $n-1$. If $\cf(P) < \aleph_n$, then all inverse systems indexed by $P$, and in particular 
  $\mb{A} \otimes E$, satisfy $\mathsf{gML}_n$. So suppose that $\cf(P) \geq \aleph_n$, and let 
  $C \subseteq \power_{\aleph_n}(P)$ witness the fact that $\mb{A}$ satisfies 
  $\mathsf{gML}_n$. Fix a left $R$-module $E$. Since the tensor product is right exact 
  and hence preserves cokernels, we know that, for all $p \leq q$ in $P$
  \[
    \frac{A_p \otimes E}{\pi^{A \otimes E}_{p,q}[A_q \otimes E]} \cong 
    \frac{A_p}{\pi^A_{p,q}[A_q]} \otimes E.
  \]
  It follows that, for all $X \subseteq Y$ in $C$, we have 
  \[
    (\mb{A} \otimes E)[X/Y] \cong \mb{A}[X/Y] \otimes E.
  \]
  Our choice of $C$ implies that, for all $X \subseteq Y$, both in $C$, 
  $\mb{A}[X/Y]$ satisfies $\mathsf{gML}_{n-1}$. The induction hypothesis then 
  implies that $\mb{A}[X/Y] \otimes E$ satisfies $\mathsf{gML}_{n-1}$, and hence 
  the club $C$ witnesses that $\mb{A} \otimes E$ satisfies $\mathsf{gML}_n$.
\end{proof}

The following theorem, together with Proposition \ref{prop: tensor}, establishes one 
of the nontrivial implications in Theorem A.

\begin{theorem} \label{theorem: gml_vanishing}
  Suppose that $n < \omega$, $P$ is a directed set of cofinality $\aleph_n$, and 
  $\mb{A} \in \mathrm{Mod}^{P^{\mathrm{op}}}$ satisfies $\mathsf{gML}_n$. Then
  \[
    \operatorname{lim}^{n+1} \mb{A} = 0.
  \]
\end{theorem}

\begin{proof}
  The proof is by induction on $n$.
  If $n = 0$, then this is the classical result asserting that the first derived 
  limit vanishes on inverse sequences satisfying the Mittag-Leffler condition.
  Thus, assume that $n > 0$ and we have proven the theorem for $n-1$.
  By replacing $P$ with a cofinal subset and appealling to 
  Proposition \ref{prop: nice_nice_filtration} and  Corollary \ref{cor: cofinal_iso}, 
  we can assume that $|P| = \cf(P) = \aleph_n$ and there is a nice filtration 
  $\langle P_\alpha \mid \alpha < \omega_n \rangle$ of $P$ such that, for each $\alpha < \omega_n$, 
  we have $|P_\alpha| < \aleph_n$.
  Let $C \subseteq \power_{\aleph_n}(P)$ be a club witnessing that $\mb{A}$ 
  satisfies $\mathsf{gML}_n$. Note that $\{\alpha < \omega_n \mid 
  P_\alpha \in C\}$ is a club in $\omega_n$. By thinning out the 
  filtration if necessary, we can assume that $P_\alpha \in C$ for all 
  $\alpha < \omega_n$, and hence, for all $\alpha < \beta < \omega_n$, 
  $\mb{A}[P_\alpha/P_\beta]$ satisfies $\mathsf{gML}_{n-1}$. By the inductive hypothesis, 
  this implies that $\operatorname{lim}^n[P_\alpha/P_\beta] = 0$, which in turn 
  implies, by Lemma \ref{lemma: ml_equiv}, that 
  \[
    \pi^{A,n}_{P_\alpha,P_\beta} \colon \operatorname{lim}^n \mb{A} \restriction P_\beta 
    \ra \operatorname{lim}^n \mb{A} \restriction P_\alpha
  \]
  is surjective.
  
  Fix a coherent $c \in K^{n+1}(\mb{A})$. We will construct $b \in K^n(\mb{A})$ trivializing 
  $c$; we will do this by specifying $b_\alpha = b \restriction P_\alpha^{[n]}$ by recursion on 
  $\alpha < \omega_n$.
  
  Note first that, for all $\alpha < \omega_n$, Fact \ref{fact: goblot} implies 
  that $\operatorname{lim}^{n+1} \mb{A} \restriction P_\alpha = 0$, and hence we can fix 
  $b^\ast_\alpha \in K^n(\mb{A} \restriction P_\alpha)$ trivializing $c \restriction 
  P_\alpha^{[n+1]}$. Begin the recursive construction by setting 
  $b_0 = b^\ast_0$. If $\beta < \omega_n$ is a limit ordinal and we have 
  defined $b_\alpha$ for all $\alpha < \beta$, then simply set $b_\beta = \bigcup\{b_\alpha 
  \mid \alpha < \beta\}$. 
  
  For the successor step, suppose that $\beta = \alpha + 1 < \omega_n$ and we have defined 
  $b_\alpha$. Note that both $b_\alpha$ and $b^\ast_\beta \restriction P_\alpha^{[n]}$ 
  trivialize $c \restriction P_\alpha^{[n+1]}$. It follows that 
  $(b_\alpha - b^\ast_\beta \restriction P_\alpha^{[n]}) \in K^n(\mb{A} \restriction P_\alpha)$ 
  is coherent. By Proposition \ref{prop: extension_surjective}, we can find a coherent 
  $d_\beta \in K^n(\mb{A} \restriction P_\beta)$ such that 
  $d_\beta$ extends $(b_\alpha - b^\ast_\beta \restriction P_\alpha^{[n]})$. Let 
  $b_\beta = b^\ast_\beta + d_\beta$. It is easily verified that $b_\beta$ extends $b_\alpha$, and 
  it follows from the fact that $b^\ast_\beta$ trivializes $c \restriction P_\beta^{[n+1]}$ 
  and $d_\beta$ is coherent that $b_\beta$ trivializes $c \restriction P_\beta^{[n+1]}$. 
  This completes the recursive construction and the proof of the theorem.
\end{proof}

We now prove Theorem A, which we restate here for convenience.

\begin{theorem} \label{theorem: gml_equiv}
  Suppose that $n < \omega$, $P$ is a directed set of cofinality 
  $\aleph_n$, and $\mb{A} \in \mathrm{Mod}^{P^{\mathrm{op}}}$. Then the following 
  are equivalent:
  \begin{enumerate}
    \item $\mb{A}$ satisfies $\mathsf{gML}_n$;
    \item $\operatorname{lim}^{n+1} \mb{A} \otimes E = 0$ for every 
    left $R$-module $E$;
    \item $\operatorname{lim}^{n+1} \mb{A} \otimes E = 0$, where $E$ is the free 
    left $R$-module of rank $\aleph_n$.
  \end{enumerate}
\end{theorem}

\begin{proof}
  The proof is by induction on $n$. The base case of $n=0$ is Emmanouil's main 
  result from \cite{emmanouil}. Thus, assume that $n > 0$ and we have established the 
  theorem for $n-1$.

  (1)$\Rightarrow$(2) follows from Proposition \ref{prop: tensor} and Theorem 
  \ref{theorem: gml_vanishing}, and (2)$\Rightarrow$(3) is trivial. We prove 
  (3)$\Rightarrow$(1). To this end, suppose that $\mb{A}$ fails to satisfy 
  $\mathsf{gML}_n$, and let $E$ be the free left $R$-module of rank $\aleph_n$. 
  We will construct a nontrivial coherent $(n+2)$-family from $\mb{A} \otimes E$, 
  thus witnessing that $\operatorname{lim}^{n+1} \mb{A} \otimes E \neq 0$.
  
  For all $A \in \mathsf{Mod}$, we have $A \otimes E \cong \bigoplus_{\omega_n} A$, 
  so we will think of $\mb{A} \otimes E$ as the inverse system
  \[
    \left\langle \bigoplus_{\omega_n} A_p, ~ \pi_{p,q} ~ \middle| ~ p,q \in P, ~ p \leq q 
    \right\rangle,
  \]
  where $\pi_{p,q} = \bigoplus_{\omega_n} \pi^A_{p,q}$ for all $p \leq q$ in $P$. 
  Given $p \in P$ and $u \in \bigoplus_{\omega_n} A_p$ we let 
  $\mathrm{sppt}(u) = \{\eta < \omega_n \mid u(\eta) \neq 0\}$, which is a finite 
  subset of $\omega_n$.
  As in the proof of Theorem \ref{theorem: gml_vanishing}, we can assume that $|P| = 
  \cf(P) = \aleph_n$ and there is a nice filtration 
  $\langle P_\alpha \mid \alpha < \omega_n \rangle$ such that, for each $\alpha < \omega_n$, 
  we have $|P_\alpha| < \aleph_n$. Since $\mb{A}$ fails to satisfy $\mathsf{gML}_n$, 
  the set
  \[
    S := \{\alpha < \omega_n \mid \exists \beta \in (\alpha,\omega_n) ~
    (\mb{A}[P_\alpha/P_\beta] \text{ fails to satisfy } \mathsf{gML}_{n-1})\}
  \]
  is stationary in $\omega_n$. By thinning out the filtration and $S$ if necessary, we can in fact 
  assume that, for all $\alpha \in S$, $\mb{A}[P_\alpha/P_{\alpha+1}]$ fails to satisfy 
  $\mathsf{gML}_{n-1}$, and by thinning out $S$ further, we may assume that 
  $\omega_{n-1}\cdot\alpha = \alpha$ for all $\alpha \in S$.
  
  We now describe the construction of a nontrivial coherent $(n+2)$-family 
  $c \in K^{n+1}(\mb{A} \otimes E)$. We define $c$ by specifying 
  $c_\alpha = c \restriction P_\alpha^{[n+1]}$ by recursion on $\alpha$, maintaining the 
  hypothesis that, for all $\alpha < \omega_n$ and all $y \in P_\alpha^{[n+1]}$, we have
  $\mathrm{sppt}(c_\alpha(y)) \subseteq \omega_{n-1} \cdot \alpha$.
  
  We begin the recursion by setting $c_0(y) = 0$ for all $y \in P_0^{[n+1]}$. 
  If $\beta < \omega_n$ is a limit ordinal and we have defined $c_\alpha$ for all 
  $\alpha < \beta$, then let $c_\beta = \bigcup\{c_\alpha \mid \alpha < \beta\}$. 
  
  Now fix an $\alpha < \omega_n$ and suppose that we have defined $c_\alpha$; we describe 
  how to define $c_{\alpha+1}$. First, by Fact \ref{fact: goblot}, we know that 
  $c_\alpha$ is trivial; we can thus fix an $(n+1)$-family $b_\alpha \in 
  K^n((\mb{A} \otimes E) \restriction P_\alpha)$ trivializing $c_\alpha$. Moreover, 
  since $\mathrm{sppt}(c_\alpha(y)) \subseteq \omega_{n-1} \cdot \alpha$ for all 
  $y \in P_\alpha^{[n+1]}$, we can require that $\mathrm{sppt}(b_\alpha(x)) 
  \subseteq \omega_{n-1} \cdot \alpha$ for all $x \in P_\alpha^{[n]}$.
  
  The construction now splits into cases depending upon whether or not $\alpha$ is in $S$. 
  Suppose first that $\alpha \notin S$. We must define $c_{\alpha+1}(y)$ for all 
  $y \in P_{\alpha+1}^{[n+1]} \setminus P_\alpha^{[n+1]}$. We do this by setting, for 
  all such $y$, 
  \[
    c_{\alpha+1}(y) = \begin{cases}
      (-1)^{n+1} b_\alpha(y^{n+1}) & \text{if } y^{n+1} \in P_\alpha^{[n]} \\ 
      0 & \text{otherwise.}
    \end{cases}
  \]
  This clearly maintains the recursion hypothesis. To verify that $c_{\alpha+1}$ is coherent, 
  fix $z \in P_{\alpha+1}^{[n+2]}$. We will explicitly deal with the following two cases; 
  the others are straightforward and are left to the reader.
  \begin{itemize}
    \item Suppose that $z = y^\frown \langle q \rangle$, where 
    $y \in P_\alpha^{[n+1]}$ and $q \in P_{\alpha+1} \setminus P_\alpha$. 
    Then
    \begin{align*}
      (\partial^{n+2} c_{\alpha+1})(z) &= (-1)^{n+2}c_\alpha(y) + 
      \sum_{i \leq n+1} (-1)^i(-1)^{n+1} b_\alpha(y^i) \\ 
      &= (-1)^{n+2}c_\alpha(y) + (-1)^{n+1} c_\alpha(y) = 0,
    \end{align*}
    where the passage from the first to the second line follows from the fact that 
    $b_\alpha$ trivializes $c_\alpha$.
    \item Suppose next that $z = x^\frown \langle p,q \rangle$, 
    where $x \in P_\alpha^{[n]}$ and $p,q \in P_{\alpha+1} 
    \setminus P_\alpha$. Then, for all $i \leq n$, we have $c_{\alpha+1}(z^i) = 0$, 
    and hence
    \begin{align*}
      (\partial^{n+2} c_{\alpha+1})(z) &= (-1)^{n+1}(-1)^{n+1}b_\alpha(x) 
      + (-1)^{n+2}(-1)^{n+1}b_\alpha(x) \\ &= 0.
    \end{align*}
  \end{itemize}
  
  Now suppose that $\alpha \in S$. Then $\mb{A}[P_\alpha/P_{\alpha+1}]$ fails to 
  satisfy $\mathsf{gML}_{n-1}$. Let $E'$ be the free left $R$-module of rank 
  $\aleph_{n-1}$. By the inductive hypothesis, 
  \[
    \operatorname{lim}^n \mb{A}[P_\alpha/P_{\alpha+1}] \otimes E' \neq 0.
  \] 
  Since $\mb{A}[P_\alpha/P_{\alpha+1}] \otimes E' \cong 
  (\mb{A} \otimes E')[P_\alpha/P_{\alpha+1}]$, we can use Lemma \ref{lemma: ml_equiv} 
  and Proposition \ref{prop: extension_surjective}
  to fix a coherent $(n+1)$-family $d_\alpha \in K^n((\mb{A} \otimes E') 
  \restriction P_\alpha)$ that does not extend to a coherent $d'_\alpha \in 
  K^n((\mb{A} \otimes E') \restriction P_{\alpha+1})$. Concretely, for all 
  $x \in P_\alpha^{[n]}$, we have $d_\alpha(x) \in \bigoplus_{\omega_{n-1}} 
  A_{x(0)}$. We now define a ``shifted" version of $d_\alpha$ by replacing the interval 
  $[0,\omega_{n-1})$ with the interval $[\alpha, \alpha + \omega_{n-1})$. More precisely, 
  define $\hat{d}_\alpha \in K^n((\mb{A} \otimes E) \restriction P_\alpha)$ by 
  setting, for all $x \in P_\alpha^{[n]}$ and all $\eta < \omega_n$,
  \[
    \hat{d}_\alpha(x)(\eta) = \begin{cases}
      d_\alpha(x)(\xi) & \text{if } \eta = \alpha + \xi \text{ and } \xi < \omega_{n-1} \\
      0 & \text{otherwise.}
    \end{cases}
  \]
  The coherence of $\hat{d}_\alpha$ follows immediately from the coherence of $d_\alpha$. 
  Now define $c_{\alpha+1}$ by setting, for all $y \in 
  P_{\alpha+1}^{[n+1]} \setminus P_\alpha^{[n+1]}$, 
  \[
    c_{\alpha+1}(y) = \begin{cases}
      (-1)^{n+1}b_\alpha(y^{n+1}) + \hat{d}_\alpha(y^{n+1}) 
      & \text{if } y^{n+1} \in P_\alpha^{[n]} \\ 
      0 & \text{otherwise.}
    \end{cases}
  \]
  This again clearly maintains the recursion hypothesis, and the verification that 
  $c_{\alpha+1}$ is coherent is exactly as in the previous case, additionally using the 
  coherence of $\hat{d}_\alpha$.
  
  This completes the description of $c$. It is clear that $c$ is a coherent element of 
  $K^{n+1}(\mb{A} \otimes E)$. To prove that it is nontrivial, suppose for the sake of 
  contradiction that $b \in K^n(\mb{A} \otimes E)$ trivializes $c$.
  Since $|P_\alpha| < \omega_n$ for all $\alpha < \omega_n$, the 
  following set is a club in $\omega_n$:
  \[
    D := \left\{\alpha < \omega_n ~ \middle| ~ \forall x \in P_\alpha^{[n]} ~ 
    [\mathrm{sppt}(b(x)) \subseteq \alpha]\right\}.
  \]
  Fix $\alpha \in D \cap S$. For each $p \in P_{\alpha+1}$, pick $q_p \in P_{\alpha+1} \setminus 
  P_\alpha$ such that $p < q_p$. Recalling that $E'$ is the free left $R$-module of rank 
  $\aleph_{n-1}$, define $e \in K^n((\mb{A} \otimes E') \restriction 
  P_{\alpha+1})$ by setting, for all $x \in P_{\alpha+1}^{[n]}$ and all 
  $\xi < \omega_{n-1}$,
  \[
    e(x)(\xi) = c(x^\frown \langle q_{x(n)}\rangle)(\alpha + \xi) - 
    b(x)(\alpha + \xi).
  \]
  It is straightforward, if a bit tedious, to use the details of the construction to 
  verify that $e$ is coherent; the critical elements $y \in 
  P_{\alpha+1}^{[n+1]}$ on which to check coherence are those containing either precisely 
  $n$ or precisely $(n+1)$ elements from $P_\alpha$. Also, for all $x \in 
  P_\alpha^{[n]}$ and all $\xi < \omega_{n-1}$, we have
  \begin{align*}
    e(x)(\xi) &= c(x^\frown \langle q_{x(n)}\rangle)(\alpha+\xi) - 
    \underbrace{b(x)(\alpha + \xi)}_{=0} \\ 
    &= \underbrace{(-1)^{n+1} b_\alpha(x)(\alpha + \xi)}_{=0} + \hat{d}_\alpha(x)(\alpha + \xi) \\ 
    &= d_\alpha(x)(\xi),
  \end{align*}
  where the fact that $b(x)(\alpha+\xi) = 0$ follows from the fact that 
  $\alpha \in D$, and the fact that $b_\alpha(x)(\alpha + \xi) = 0$ follows from 
  the recursion hypothesis and the fact that $\omega_{n-1} \cdot \alpha = \alpha$.
  Thus, $e \in K^n((\mb{A} \otimes E') \restriction P_{\alpha+1})$ is a coherent extension 
  of $d_\alpha$, contradicting the choice of $d_\alpha$ and completing the proof of the 
  theorem.
\end{proof}

We can now easily establish some basic facts about $\mathsf{gML}_n$. For example, 
it passes to direct summands:

\begin{proposition} \label{prop: direct_summand}
  Suppose that $n < \omega$, $P$ is a directed set, and $\mb{A}, \mb{A}^0, 
  \mb{A}^1 \in \mathrm{Mod}^{P^{\mathrm{op}}}$ are such that 
  $\mb{A} = \mb{A}^0 \oplus \mb{A}^1$. If $\mb{A}$ satisfies 
  $\mathsf{gML}_n$, then so does $\mb{A}^0$.
\end{proposition}

\begin{proof}
  Suppose that $\mb{A}^0$ fails to satisfy $\mathsf{gML}_n$. 
  Let $E$ be the free left $R$-module of rank $\aleph_n$. By Theorem 
  \ref{theorem: gml_equiv}, $\operatorname{lim}^{n+1} \mb{A}^0 \otimes E 
  \neq 0$. Since $\operatorname{lim}^{n+1}$ is finitely additive, we have
  \[
    \operatorname{lim}^{n+1} \mb{A} \otimes E \cong \left( 
    \operatorname{lim}^{n+1} \mb{A}^0 \otimes E \right) \oplus 
    \left(\operatorname{lim}^{n+1} \mb{A}^1 \otimes E \right),
  \]
  and hence $\operatorname{lim}^{n+1} \mb{A} \otimes E \neq 0$. Another 
  application of Theorem \ref{theorem: gml_equiv} implies that 
  $\mb{A}$ fails to satisfy $\mathsf{gML}_n$.
\end{proof}

We can also show that the $\mathsf{gML}_n$ principles are decreasing in strength 
as $n$ increases.

\begin{proposition}
  Suppose that $m < n < \omega$, $P$ is a directed set, and $\mb{A} \in 
  \mathrm{Mod}^{P^{\mathrm{op}}}$. If $\mb{A}$ satisfies $\mathsf{gML}_m$, then 
  it satisfies $\mathsf{gML}_n$.
\end{proposition}

\begin{proof}
  We will prove that, for all $n < \omega$ and every inverse 
  system $\mb{A}$, if $\mb{A}$ satisfies $\mathsf{gML}_n$, then it satisfies 
  $\mathsf{gML}_{n+1}$. 
  
  Suppose first that $n = 0$, and fix a directed set $P$ and an $\mb{A} \in 
  \mathrm{Mod}^{P^{\mathrm{op}}}$ such that $\mb{A}$ satisfies $\mathsf{gML}_0$, 
  i.e., the classical Mittag-Leffler condition. If $\cf(P) \leq \aleph_0$, 
  then $\mb{A}$ satisfies $\mathsf{gML}_1$ for trivial reasons, so assume that 
  $\cf(P) > \aleph_0$. 
  
  \begin{claim}
    There is a club $C \subseteq \power_{\omega_1}(P)$ such that, for all $X \in C$, 
    $\mb{A} \restriction X$ satisfies $\mathsf{gML}_0$.
  \end{claim}
  
  \begin{proof}
    Since $\mb{A}$ satisfies $\mathsf{gML}_0$, we can fix, for each $p \in P$, a 
    $q_p \geq p$ such that, for all $r \geq q_p$, we have 
    \[
      \pi^A_{pr}[A_r] = \pi^A_{pq_p}[A_{q_p}].
    \]
    Let $C$ be the set of $X \in \power_{\omega_1}(P)$ such that, for all $p \in X$, 
    we also have $q_p \in X$. Then $C$ is a club in $\power_{\omega_1}(P)$ and 
    $\mb{A} \restriction X$ satisfies $\mathsf{gML}_0$ for all $X \in C$.
  \end{proof}
  
  We claim that the club $C$ from the claim witnesses the fact that $\mb{A}$ 
  satisfies $\mathsf{gML}_1$. To this end, fix $X \subseteq Y$, both in $C$, 
  and let 
  \[
    \mb{A}[X/Y] = \langle B_r, \pi_{rs} \mid r,s \in X \hat{\times} Y, 
    r \leq s \rangle.
  \]
  Fix $(p,q) \in X \hat{\times} Y$. Since $\mb{A} \restriction X$ satisfies 
  $\mathsf{gML}_0$, we can find $p' \in X$ such that $p' \geq p$ and, for all 
  $q \in X$ with $q \geq p'$, we have $\pi^A_{pq}[A_q] = \pi^A_{pp'}[A_{p'}]$. 
  Find $q' \in Y$ such that $q' \geq p'$ and $q' \geq q$. Then 
  $(p',q') \in X \hat{\times} Y$, $(p',q') \geq (p,q)$, and, for all $r \in 
  X \hat{\times} Y$ with $r \geq (p',q')$, we have
  \[
    \pi_{(p,q),r}[B_r] = \pi_{(p,q),(p',q')}[B_{p',q'}].
  \]
  It follows that $\mb{A}[X/Y]$ satisfies $\mathsf{gML}_0$, and hence 
  $\mb{A}$ satisfies $\mathsf{gML}_1$.
  
  Now suppose that $n > 0$, and again fix a directed set $P$ and an $\mb{A} 
  \in \mathrm{Mod}^{P^{\mathrm{op}}}$ satisfying $\mathsf{gML}_n$. If 
  $\cf(P) \leq \aleph_n$, then $\mb{A}$ satisfies $\mathsf{gML}_{n+1}$ for 
  trivial reasons, so assume that $\cf(P) > \aleph_n$. Fix a club 
  $C \subseteq \power_{\aleph_n}(P)$ witnessing the fact that $\mb{A}$ 
  satisfies $\mathsf{gML}_n$. By shrinking $C$ if necessary, we may assume 
  that there is a function $f:[P]^2 \ra \power_{\aleph_n}(P)$ such 
  that $C = C(f)$. Let $C'$ be the set of $X \in \power_{\aleph_{n+1}}(P)$ 
  such that $|X| = \aleph_n$ and $f(\{x,y\}) \subseteq X$ for all $\{x,y\} \in [P]^2$. 
  Then $C'$ is a club in $\power_{\aleph_{n+1}}(P)$ and, for all $X \in C'$, 
  $C \cap \power_{\aleph_n}(X)$ is club in $\power_{\aleph_n}(X)$. It follows that, 
  for all $X \in C'$, $\mb{A} \restriction X$ satisfies $\mathsf{gML}_n$, 
  as witnessed by $C \cap \power_{\aleph_n}(X)$.
  
  We claim that $C'$ witnesses the fact that $\mb{A}$ satisfies 
  $\mathsf{gML}_{n+1}$. To this end, fix $X \subseteq Y$, both in $C'$. 
  We must show that $\mb{A}[X/Y]$ satisfies $\mathsf{gML}_n$. By Theorem 
  \ref{theorem: gml_equiv}, this is equivalent to showing that 
  $\operatorname{lim}^{n+1} \mb{A}[X/Y] \otimes E = 0$, where $E$ is the 
  free left $R$-module of rank $\aleph_n$. Since $\mb{A}[X/Y] \otimes E \cong 
  (\mb{A} \otimes E)[X/Y]$, Lemma \ref{lemma: ml_equiv} implies that  
  this is equivalent to showing that the map 
  \[
    \pi^{A \otimes E,n+1}_{X,Y} \colon \operatorname{lim}^{n+1}(\mb{A} \otimes E) 
    \restriction Y \ra \operatorname{lim}^{n+1}(\mb{A} \otimes E) \restriction X
  \]
  is surjective. However, because $\mb{A} \restriction X$ satisfies 
  $\mathsf{gML}_n$, Theorem \ref{theorem: gml_equiv} implies that 
  $\operatorname{lim}^{n+1}(\mb{A} \otimes E) \restriction X = 0$, so the 
  desired conclusion follows trivially.
\end{proof}

Given $m < n < \omega$, it is straightforward to find a directed set 
$P$ and an $\mb{A} \in \mathrm{Mod}^{P^{\mathrm{op}}}$ that fails to 
satisfy $\mathsf{gML}_m$ but satisfies $\mathsf{gML}_n$ for trivial reasons, i.e., 
because $\cf(P) < \aleph_n$. Let us now isolate a family of such systems 
that will be relevant later.

Suppose that $n < \omega$ and $\bar{u} = \langle u_\alpha \mid \alpha < \omega_n 
\rangle$ is a strictly $\subseteq$-increasing sequence of sets, and 
let $u^\ast = \bigcup\{u_\alpha \mid \alpha < \omega_n\}$.
Define a system $\mb{B}^{\bar{u}} \in \mathsf{Ab}^{\omega_n^{\mathrm{op}}}$ 
as follows:
\begin{itemize}
  \item for all $\alpha < \omega_n$, let 
  \[
    B^{\bar{u}}_\alpha = \bigoplus_{u^\ast \setminus u_\alpha} \bb{Z};
  \]
  \item for all $\alpha < \beta < \omega_n$, $\pi^{B^{\bar{u}}}_{\alpha, 
  \beta}$ is the natural embedding of $B^{\bar{u}}_\beta$ into $B^{\bar{u}}_\alpha$ 
  induced by the inclusion $(u^\ast \setminus u_\beta) \hookrightarrow 
  (u^\ast \setminus u_\alpha)$.
\end{itemize}

\begin{proposition} \label{prop: b_gml}
  Suppose that $n < \omega$ and $\bar{u}$ is a $\subsetneq$-increasing 
  sequence of sets of length $\omega_n$. Then 
  $\mb{B}^{\bar{u}}$ fails to satisfy $\mathsf{gML}_n$. 
\end{proposition}

\begin{proof}
  The proof is by induction on $n$. If $n = 0$, then the conclusion follows 
  immediately from the definitions. So suppose that $n > 0$ and we have 
  established the proposition for $n - 1$. Let $\mb{B} = \mb{B}^{\bar{u}} = 
  \langle B_\alpha, \pi_{\alpha\beta} \mid \alpha \leq \beta < \omega_n \rangle$. 
  We claim that, for all $\alpha < \beta$, both of cofinality $\aleph_{n-1}$, 
  the quotient system $\mb{B}[\alpha/\beta]$ fails to satisfy 
  $\mathsf{gML}_{n-1}$, which will establish this instance of the proposition. 
  Fix such $\alpha < \beta$, and let $\langle \alpha_i \mid i < \omega_{n-1} \rangle$ 
  and $\langle \beta_i \mid i < \omega_{n-1} \rangle$ be increasing, cofinal 
  sequences in $\alpha$ and $\beta$, respectively, with 
  $\beta_0 > \alpha$. Let $u^\ast_\alpha := \bigcup\{u_\eta \mid \eta < \alpha\}$.
  
  Notice that the sequence $\langle (\alpha_i,\beta_i) \mid i < \omega_{n-1} 
  \rangle$ is cofinal in $\alpha \hat{\otimes} \beta$, so 
  $\mb{B}[\alpha/\beta]$ is equivalent to the system $\mb{A} = \langle 
  A_i, \pi^A_{ij} \mid i \leq j < \omega_{n-1} \rangle$ defined as follows:
  \begin{itemize}
    \item for all $i < \omega_{n-1}$, 
    \[
      A_i = \frac{B_{\alpha_i}}{B_{\beta_i}} \cong \bigoplus_{u_{\beta_i} \setminus 
      u_{\alpha_i}} \bb{Z} \cong \bigoplus_{u^\ast_\alpha \setminus 
      u_{\alpha_i}} \bb{Z} \oplus \bigoplus_{u_{\beta_i} \setminus u^\ast_\alpha} 
      \bb{Z};
    \]
    \item for all $i \leq j < \omega_{n-1}$, define $\pi^A_{ij}$ as the direct 
    sum of the natural embedding from $\bigoplus_{u^\ast_\alpha \setminus 
    u_{\alpha_j}} \bb{Z}$ into $\bigoplus_{u^\ast_\alpha \setminus 
    u_{\alpha_i}} \bb{Z}$ and the natural projection from $\bigoplus_{u_{\beta_j} 
    \setminus u^\ast_\alpha} \bb{Z}$ to $\bigoplus_{u_{\beta_i} \setminus 
    u^\ast_\alpha} \bb{Z}$.
  \end{itemize}
  In particular, we can express $\mb{A}$ as $\mb{A}^0 \oplus \mb{A}^1$, where, for all 
  $i < \omega_{n-1}$, $A^0_i = \bigoplus_{u^\ast_\alpha \setminus 
  u_{\alpha_i}} \bb{Z}$ and $A^1_i = \bigoplus_{u_{\beta_i} \setminus 
  u^\ast_\alpha} \bb{Z}$. Letting $\bar{v} = \langle u_{\alpha_i} \mid 
  i < \omega_{n-1} \rangle$, we see that 
  $\mb{A}^0 = \mb{B}^{\bar{v}}$. By the induction hypothesis, $\mb{A}^0$ fails to 
  satisfy $\mathsf{gML}_{n-1}$. By Proposition \ref{prop: direct_summand}, 
  $\mb{A}$, and hence $\mb{B}[\alpha/\beta]$, fails to satisfy $\mathsf{gML}_{n-1}$ 
  as well, thus completing the proof.
\end{proof}

We now give (consistent) examples of inverse systems 
that separate these principles for slightly more nontrivial reasons.

Given cardinals $\kappa \leq \lambda$, we think of $\power_\kappa(\lambda)$ as a 
directed set, ordered by $\subseteq$, and we define an inverse system 
\[
  \mb{B}^{\kappa,\lambda} = \langle B_u, \pi_{uv} \mid u \subseteq v 
  \in \power_\kappa(\lambda) \rangle
\]
from $\mathsf{Ab}^{\power_\kappa(\lambda)^{\mathrm{op}}}$ as follows:
\begin{itemize}
  \item for all $u \in \power_\kappa(\lambda)$, $B_u = \bigoplus_{\lambda \setminus 
  u} \bb{Z}$;
  \item for all $u \subseteq v \in \power_\kappa(\lambda)$, $\pi_{uv}$ is defined 
  by setting, for all $x \in B_v$ and all $\alpha \in \lambda \setminus u$,
  \[
    \pi_{uv}(x)(\alpha) = \begin{cases}
      x(\alpha) & \text{if } \alpha \notin v \\ 
      0 & \text{if } \alpha \in v.
    \end{cases}
  \]
\end{itemize}

\begin{theorem}
  For every cardinal $\lambda > \aleph_0$, 
  $\mb{B}^{\aleph_0,\lambda}$ satisfies $\mathsf{gML}_1$ but not 
  $\mathsf{gML}_0$.
\end{theorem}

\begin{proof}
  Let $\lambda$ be an uncountable 
  cardinal, and let $\mb{B} = \mb{B}^{\aleph_0,\lambda} = 
  \langle B_u, \pi_{uv} \mid u \subseteq v \in \power_{\aleph_0}(\lambda) \rangle$.
  Note that, for all $u \subsetneq v \subsetneq w$ in $\power_{\aleph_0}(\lambda)$, 
  we have $\pi_{uv}[B_v] \neq \pi_{uw}[B_w]$, so $\mb{B}$ fails to 
  satisfy $\mathsf{gML}_0$. 
  
  Let $C_0$ be a club in $\power_{\aleph_1}(\lambda)$. For each 
  $X \in C_0$, let $P_X = \power_{\aleph_0}(X)$. Then 
  $C = \{P_X \mid X \in C_0\}$ is a club in 
  $\power_{\aleph_1}(\power_{\aleph_0}(\lambda))$. We claim that it witnesses the fact 
  that $\mb{B}$ satisfies $\mathsf{gML}_1$. To this end, fix 
  $X \subseteq Y$, both in $C_0$. We will prove that 
  $\mb{B}[P_X/P_Y]$ satisfies $\mathsf{gML}_0$. For ease of notation, let 
  $\mb{B}[P_X/P_Y] = \langle B'_r, \pi'_{rs} \mid r,s \in P_X \hat{\times} 
  P_Y, ~ r \leq s \rangle$.
  
  Fix $(u,v) \in P_X \hat{\times} P_Y$, and note that
  \begin{align} \label{align: quotient_calc}
    B'_{(u,v)} = \frac{\bigoplus_{\lambda \setminus u} 
    \bb{Z}}{\bigoplus_{\lambda \setminus v} \bb{Z}} \cong 
    \bigoplus_{v \setminus u} \bb{Z}.
  \end{align}
  Let $u' = v \cap X$. Then, for all $r \in P_X \hat{\times} P_Y$ with 
  $r \geq (u',v)$, we have $\pi'_{(u,v),r}[B'_r] \cong \bigoplus_{v \setminus X} 
  \bb{Z}$ via the isomorphism implicit in (\ref{align: quotient_calc}). 
  It follows that $\mb{B}[P_X/P_Y]$ satisfies $\mathsf{gML}_0$ and hence 
  $\mb{B}$ satisfies $\mathsf{gML}_1$.
\end{proof}

To prove similar results for larger values of $n$, we invoke the notion of 
\emph{cofinal Kurepa families}. We direct the reader to \cite{kurepa_cc} for
more discussion of cofinal Kurepa families and their use in the study of 
derived limits.

\begin{definition}
  Given a set $X$ and a regular infinite cardinal $\kappa < |X|$, a 
  \emph{$\kappa$-Kurepa family} on $X$ is a collection 
  $\mathscr{F} \subseteq \power_{\kappa^+}(X)$ such that, for every 
  set $y \in \power_{\kappa^+}(X)$, the set
  \[
    \mathscr{F} \restriction y := \{x \cap y \mid x \in \mathscr{F}\}
  \]
  has cardinality at most $\kappa$. A $\kappa$-Kurepa family on $X$ is 
  called \emph{cofinal} if, moreover, it is cofinal in $(\power_{\kappa^+}(X), 
  \subseteq )$.
\end{definition}

\begin{remark}
    Suppose that $n < \omega$. It is shown in \cite{kurepa_cc} that, 
    if $\aleph_n^{<\aleph_n} = \aleph_n$, then there exists a cofinal 
    $\aleph_n$-Kurepa family on every cardinal $\lambda \in (\aleph_n, 
    \aleph_{\omega_n})$ and, if $V = L$, then there exists a cofinal 
    $\aleph_n$-Kurepa family on every cardinal $\lambda > \aleph_n$; 
    there are therefore many scenarios in which the hypothesis of the 
    ``moreover" clause in the following theorem is satisfied.
\end{remark}

\begin{theorem}
  Suppose that $0 < n < \omega$ and $\lambda > \aleph_n$. Then 
  $\mb{B}^{\aleph_n,\lambda}$ fails to satisfy $\mathsf{gML}_n$.
  Moreover, if there exists a cofinal $\aleph_{n-1}$-Kurepa family on 
  $\lambda$, then $\mb{B}^{\aleph_n,\lambda}$ satisfies 
  $\mathsf{gML}_{n+1}$.
\end{theorem}

\begin{proof}
  Let $\mb{B} = \mb{B}^{\aleph_n,\lambda}$, and let $P$ denote 
  the directed set $\power_{\aleph_n}(\lambda)$. We first show that 
  $\mb{B}$ fails to satisfy $\mathsf{gML}_n$. To this end, fix a club 
  $C \subseteq \power_{\aleph_n}(P)$. We will find 
  $P_0 \subseteq P_1$ in $C$ such that $\mb{B}[P_0/P_1]$ fails to 
  satisfy $\mathsf{gML}_{n-1}$.
  
  Let $S$ be the set of all $P' \in \power_{\aleph_n}(P)$ 
  for which $P'$ contains a cofinal subset that is linearly ordered 
  by $\subsetneq$ with order type $\omega_{n-1}$. It is easily verified that 
  $S$ is stationary in $\power_{\aleph_n}(P)$, so we can find $P_0 \in S \cap C$. 
  Let $\bar{u} = \langle u_\alpha \mid \alpha < \omega_{n-1} \rangle$ be 
  a $\subsetneq$-increasing enumeration of a cofinal subset of $P_0$, and 
  let $u^\ast = \bigcup\{u_\alpha \mid \alpha < \omega_{n-1}\}$. Find 
  $P_1 \in S \cap C$ with $u^\ast \in P_1$, and let $\langle v_\alpha 
  \mid \alpha < \omega_{n-1} \rangle$ be a $\subsetneq$-increasing enumeration 
  of a cofinal subset of $P_1$, with $u^\ast \subseteq v_0$.
  
  Note that $\langle (u_\alpha,v_\alpha) \mid \alpha < \omega_{n-1} \rangle$ 
  is cofinal in $P_0 \hat{\times} P_1$. Therefore, $\mb{B}[P_0/P_1]$ is 
  equivalent to the inverse system $\mb{A} = \langle A_\alpha, \pi^A_{\alpha,\beta} 
  \mid \alpha \leq \beta < \omega_{n-1} \rangle$, where
  \begin{itemize}
    \item for all $\alpha < \omega_{n-1}$, 
    \[
      A_\alpha = \frac{B_{u_\alpha}}{\pi^B_{u_\alpha v_\alpha}[B_{v_\alpha}]} 
      \cong \bigoplus_{v_\alpha \setminus u_\alpha} \bb{Z} \cong 
      \bigoplus_{u^* \setminus u_\alpha} \bb{Z} \oplus \bigoplus_{v_\alpha 
      \setminus u^*} \bb{Z};
    \]
    \item and, for all $\alpha < \beta < \omega_{n-1}$, 
    \[
      \pi^A_{\alpha,\beta} \colon \bigoplus_{v_\beta \setminus u_\beta} \bb{Z} 
      \ra \bigoplus_{v_\alpha \setminus u_\alpha} \bb{Z}
    \]
    is defined by setting, for all $x \in \bigoplus_{v_\beta \setminus u_\beta} 
    \bb{Z}$ and all $\eta \in v_\alpha \setminus u_\alpha$,
    \[
      \pi^A_{\alpha,\beta}(x)(\eta) = \begin{cases}
        x(\eta) & \text{if } \eta \notin u_\beta \\ 
        0 & \text{if } \eta \in u_\beta.
      \end{cases}
    \]
  \end{itemize}
  We can now decompose $\mb{A}$ as $\mb{A}^0 \oplus \mb{A}^1$, where, for 
  all $\alpha \leq \beta < \omega_{n-1}$, we have 
  $A^0_\alpha = \bigoplus_{u^\ast \setminus u_\alpha}$, $A^1_\alpha = 
  \bigoplus_{v_\alpha \setminus u^\ast}$, and $\pi^{A^0}_{\alpha\beta}$ and 
  $\pi^{A^1}_{\alpha\beta}$ are induced by $\pi^A_{\alpha\beta}$ in the obvious way.
  Then $\mb{A}^0 = \mb{B}^{\bar{u}}$, which, by Proposition \ref{prop: b_gml}, 
  fails to satisfy $\mathsf{gML}_{n-1}$. It follows that $\mb{B}[P_0/P_1]$ fails 
  to satisfy $\mathsf{gML}_{n-1}$, and thus $\mb{B}$ fails to satisfy 
  $\mathsf{gML}_n$.
  
  Now suppose that there is a cofinal $\aleph_{n-1}$-Kurepa family on 
  $\lambda$. It is proven in \cite{kurepa_cc} that this hypothesis implies 
  that $\operatorname{lim}^{n+2} \mb{B} = 0$. A careful reading of the proof 
  reveals that the same argument implies that $\operatorname{lim}^{n+2} 
  \mb{B} \otimes E = 0$ for every free left $R$-module $E$. By Theorem 
  \ref{theorem: gml_equiv}, it follows that $\mb{B}$ satisfies 
  $\mathsf{gML}_{n+1}$.
\end{proof}

\section{Diagrams of polynomials} \label{section: polynomials}

In this section, we prove Theorem B, answering a question of Alvite Paz\'{o}. 
We begin by giving a precise account of the question.

Fix a field $F$. For all ordinals $\gamma$, define the set of variables $X_\gamma:=\{x_\alpha \mid 
\alpha < \gamma\}$, and let $F[X_\gamma]$ denote the ring of polynomials over $F$ with 
variables in $X_\gamma$.

Let $P_{\gamma}$ denote the directed set of monic monomials over $X_\gamma$ ordered by $p \leq q$ if 
and only if $q$ is divisible by $p$. Then, $\cf(P_\gamma)=\max \{\omega, |\gamma|\}$. If 
$\kappa$ is a cardinal and $\langle \gamma_\eta \mid \eta < \cf(\kappa) \rangle$ is 
an increasing, continuous 
sequence of ordinals converging to $\kappa$, then $\langle P_{\gamma_\eta} \mid \eta < 
\cf(\kappa) \rangle$ is a nice filtration of $P_\kappa$.

Let $\kappa$ be a cardinal, and let $R = K[X_\kappa]$. We are interested in the inverse system 
$\textbf{A}^\kappa \in \mathsf{Mod}^{(P_\kappa)^{\mathrm{op}}}$ given by:
\begin{itemize}
    \item $A^\kappa_p = F[X_\kappa]/\langle p \rangle$ for all $p \in P_\kappa$, where 
    $\langle p \rangle$ denotes the ideal of $F[X_\kappa]$ generated by $p$.
    \item For all $p \leq q$, $\pi^{A^\kappa}_{pq}$ is the map that sends, for every polynomial 
    $u \in F[X_\kappa]$, 
    the equivalence class $[u] \in A^\kappa_q$ to the equivalence class $[u] \in A^\kappa_p$. 
    Note that this map is well-defined, since $p \leq q$ if and only if $\langle q \rangle 
    \subseteq \langle p \rangle$.
\end{itemize}

Alvite Paz\'{o} asked for a determination of conditions under which 
$\dlim^n \mb{A}^\kappa = 0$, 
where $0 < n < \omega$ and $\kappa$ is an infinite cardinal. Note that the transition maps 
in $\mb{A}^\kappa$ are surjective, and hence $\mb{A}^\kappa$ satisfies the Mittag-Leffler 
condition. Hence, by Fact \ref{fact: goblot_intro}, for all $m < n < \omega$, we have 
$\dlim^n \mb{A}^{\aleph_m} = 0$. We show that this is sharp and, moreover, for all $0 < n < 
\omega$, $\aleph_n$ is the \emph{unique} cardinal $\kappa$ for which $\dlim^n \mb{A}^\kappa 
\neq 0$, thus providing a complete answer to Alvite Paz\'{o}'s question.

To aid our study of $\textbf{A}^\kappa$, we isolate two further inverse systems, $\textbf{B}^\kappa, \textbf{C}^\kappa \in \mathsf{Mod}^{(P_\kappa)^{\mathrm{op}}}$, 
as follows:
\begin{itemize}
    \item For all $p \in P_\kappa$, let $B^\kappa_p = F[X_\kappa]$ and $C^\kappa_p=\langle p \rangle$.
    \item For $p \leq q \in P_\kappa$, the maps $\pi^{B^\kappa}_{pq}$, $\pi^{C^\kappa}_{pq}$ 
    are the identity and the inclusion maps, respectively.
\end{itemize}

From these systems we define in the obvious way the exact sequence

$$
    0 \xrightarrow{} \textbf{C}^\kappa  \xrightarrow{} \textbf{B}^\kappa  \xrightarrow{} \textbf{A}^\kappa  \xrightarrow{} 0,
$$

which induces a long exact sequence
\begin{figure}[H]
    \centering
    \begin{tikzcd} 
      0 \rar & \dlim \textbf{C}^\kappa \rar & \dlim \textbf{B}^\kappa \rar & \dlim \textbf{A}^\kappa \ar[out=-20, in=160]{dll} \\ &
      \dlim^1 \textbf{C}^\kappa \rar & \dlim^1 \textbf{B}^\kappa \rar & \dlim^1 \textbf{A}^\kappa \ar[out=-20, in=160]{dll} \\ &
      \dlim^2 \textbf{C}^\kappa \rar & \dlim^2 \textbf{B}^\kappa \rar & \dlim^2 \textbf{A}^\kappa \ar[out=-20, in=160]{dll}\\ &
      \dlim^3 \textbf{C}^\kappa \rar &  \cdots \quad \quad  &
    \end{tikzcd}
    \label{Diagram: Long exact sequence for polynomials}
\end{figure}

Since $\textbf{B}^\kappa$ is a constant system, we know that $\dlim^{n} \textbf{B}^\kappa = 0$ for all $n \geq 1$. Therefore, for all $n \geq 1$,

$$
    \dlim^{n} \textbf{A}^\kappa \cong \dlim^{n + 1} \textbf{C}^\kappa.
$$

So, we compute the derived limits of $\textbf{A}^\kappa$ by studying the system $\textbf{C}^\kappa$ 
instead. Using arguments similar to those at the end of the previous section, one can readily 
show that, for all $n < \omega$, $\mb{C}^{\aleph_n}$ fails to satisfy $\mathsf{gML}_n$, 
and hence $\dlim^{n+1} \mb{C}^{\aleph_n} \otimes E \neq 0$, where $E$ is the free left 
$K[X_{\aleph_n}]$-module of rank $\aleph_n$. Through a more careful analysis, we will be able 
to prove a strengthening of this result, so we leave the direct verification of the failure 
of $\mathsf{gML}_n$ to the interested reader.

We begin our analysis with the following remark, which follows immediately from the definition 
of $\mb{C}^\kappa$.

\begin{remark}\label{Remark: lim0 C}
    Let $\kappa$ be a cardinal. For all non-zero ordinals $\gamma \leq \kappa$,
    \[
        \dlim (\textbf{C}^\kappa \upharpoonright P_\gamma) = 0.    
    \]    
\end{remark}

\begin{notation}
  Suppose that $\kappa$ is a cardinal, $i \leq n < \omega$, $y \in (P_\kappa)^{[n]}$, and 
  $\delta < \kappa$. Then we let
  \[
    y \pcon{i} x_\delta := \langle y(0), \ldots, y(i), y(i)x_\delta, \ldots, y(n) x_\delta 
    \rangle \in (P_\kappa)^{[n+1]}.
  \]
\end{notation}

Let us fix some useful terminology for what follows. Suppose that $p \in 
F[X_\kappa]$ is of the form 
\[
  p = \sum_{j < k} a_j p_j,
\]
where $k < \omega$ and, for $j < k$, $a_j$ is a nonzero integer and 
$p_j \in P_\kappa$. If $\delta < \kappa$, then we say that $x_\delta$ 
\emph{appears in $p$} if there exists $j < k$ such that 
$x_\delta \leq_{P_\kappa} p_j$, i.e., $p_j$ is divisible by $x_\delta$.

\begin{lemma}\label{Lemma: families do not extend in C}
    Let $\kappa$ be an infinite cardinal, and suppose that $\gamma < \kappa$ and $n < \omega$. 
    Let $c \in K^{n+1}[\mb{C}^\kappa \upharpoonright P_\gamma]$, and let $\delta < \kappa$ be such that $\gamma < \delta$ and $x_\delta$ does not appear in $c(y)$ for any $y \in (P_\alpha)^{[n+1]}$. If $c$ is coherent and nontrivial, then $c$ does not extend coherently to $K^{n+1}[\mb{C}^\kappa \upharpoonright P_{\delta+1}]$.
\end{lemma}

\begin{proof}
     Assume that some coherent $\tilde{c} \in K^{n+1}[\textbf{C}^\kappa \upharpoonright P_{\delta+1}]$ extends $c$. We define $\tilde{b} \in K^n[\textbf{C}^\kappa \upharpoonright P_{\gamma}]$ by letting, for all $y \in (P_\alpha)^{[n]}$,
     \[
        \tilde{b}(y) := \sum_{i\leq n} (-1)^{i+1} \tilde{c}(y \pcon{i} x_\delta).
     \]

     Fix $y \in (P_\gamma)^{[n+1]}$. Since $\tilde{c}$ is coherent, we have
     \[
       (\partial^{n+2} \tilde{c})(y \pcon{i} x_\delta) = 0
     \]
     for all $i \leq n+1$. Therefore,      
     \begin{align*}
         0 &= \sum_{i=0}^{n+1} (-1)^{i} (\partial^{n+2} \tilde{c})(y \pcon{i} x_\delta) \\
         &= \sum_{i = 0}^{n+1} (-1)^{i} \left ( \sum_{j = 0}^{n+2} (-1)^j 
         \tilde{c}((y \pcon{i} x_\delta)^j) \right ) \\
         &= \sum_{i = 0}^{n+1} (-1)^{i} \left ( \sum_{j=0}^{i-1} (-1)^j 
         \tilde{c}(y^j \pcon{i-1} x_\delta) + (-1)^i \tilde{c}(y(0), \ldots, y(i-1), 
         y(i)x_\delta, \ldots, y(n+1)x_\delta) \right. \\ 
         & \left. \quad + (-1)^{i+1} \tilde{c}(y(0), \ldots, y(i), y(i+1) x_\delta, 
         \ldots, y(n+1)x_\delta) + \sum_{j = i+2}^{n+2} (-1)^j 
         \tilde{c}(y^{j-1} \pcon{i} x_\delta) \right).
     \end{align*}

     By bringing the terms corresponding to $(i = 0, j = 0)$ and 
     $(i = n+1,j= n+2)$ outside of the double sum and 
     reindexing the remaining terms, we obtain

     \begin{align*}
         0
         &= \sum_{i=0}^{n} (-1)^{i} \left ( \sum_{j=0}^{i} (-1)^{j+1} 
         \tilde{c}(y^j \pcon{i} x_\delta) \right. \\ & \left. \quad + (-1)^{i+2} \tilde{c}(y(0), \ldots, y(i), 
         y(i+1) x_\delta, \ldots, y(n+1) x_\delta) \right. \\
         & \left. \quad + (-1)^{i+1} \tilde{c}(y(0), \ldots, y(i), y(i+1) x_\delta, \ldots, 
         y(n+1) x_\delta) + \sum_{j=i+2}^{n+2} (-1)^j \tilde{c}(y^{j-1} \pcon{i} x_\delta) 
         \right ) \\
         & \quad + (-1)^0 (-1)^0 \tilde{c}(y(0)x_\delta, \ldots, y(n+1)x_\delta) + 
         (-1)^{n+1}(-1)^{n+2} \tilde{c}(y(0), \ldots, y(n+1)) \\
          &= \sum_{i=0}^{n} (-1)^{i} \left ( \sum_{j=0}^{i} (-1)^{j+1} 
          \tilde{c}(y^j \pcon{i} x_\delta) + \sum_{j=i+1}^{n+1} (-1)^{j+1} 
          \tilde{c}(y^j \pcon{i} x_\delta) \right) \\
          & \quad + \tilde{c}(y(0)x_\delta, \ldots, y(n+1)x_\delta) - c(y).
    \end{align*}

So, switching the order of the summations,
    \begin{align*}
         c(y) 
         &= \tilde{c}(y(0)x_\delta, \ldots, y(n+1)x_\delta) + 
         \sum_{j=0}^{n+1}(-1)^j \left( \sum_{i = 0}^n (-1)^{i+1} 
         \tilde{c}(y^j \pcon{i} x_\delta) \right) \\
         &= \tilde{c}(y(0)x_\delta, \ldots, y(n+1)x_\delta) + 
         \sum_{j=0}^{n+1} (-1)^j \tilde{b}(y^j) \\
         &= \tilde{c}(y(0)x_\delta, \ldots, y(n+1)x_\delta) + (\partial^{n+1} \tilde{b})(y).
     \end{align*}

      Note that $\tilde{c}(y(0)x_\delta, \ldots, y(n+1)x_\delta) \in \langle 
      y(0)x_\delta \rangle$, and, therefore, $x_\delta$ appears in all of its terms. 
      For all $y \in (P_\gamma)^{[n]}$, define $b(y)$ by removing all terms in which 
      $x_\delta$ appears from $\tilde{b}(y)$. Because $x_\delta$ does not appear in 
      $c(y)$ for any $y \in (P_\gamma)^{[n+1]}$, it follows that $b$ must trivialize
      $c$, contradicting the assumed nontriviality of $c$.
\end{proof}

The following theorem establishes half of Theorem B.

\begin{theorem}\label{Thm: The derived limits of C vanish under the diagonal}
    For all $n < \omega$ and all cardinals $\kappa > \omega_{n}$, $\dlim^{n+1} \mb{C}^\kappa = 0$.
\end{theorem}

\begin{proof}
    We use induction on $n < \omega$ to prove that, for all cardinals $\kappa \geq \mu > \omega_n$, $\dlim^{n+1} \mb{C}^\kappa \upharpoonright P_\mu = 0$. The proposition is the particular case when $\kappa = \mu$.

    Before starting the induction, note that, for all $n < \omega$, all cardinals 
    $\kappa \geq \mu$, and all ordinals $\gamma < \mu$, $\dlim^{n} (\textbf{C}^\kappa \upharpoonright P_\mu) \upharpoonright P_\gamma \cong \dlim^{n} \textbf{C}^\kappa \upharpoonright P_\gamma$. Also, by renaming the variables, it is easy to see that $\dlim^{n} \textbf{C}^\kappa \upharpoonright P_\gamma \cong \dlim^{n} \textbf{C}^\kappa \upharpoonright P_{|\gamma|}$.
    
    For the base case, suppose that $n=0$, and fix cardinals $\kappa \geq \mu > \omega_0$. Assume for a contradiction that there is a nontrivial, coherent family $c \in K^1[\textbf{C}^\kappa \upharpoonright P_\mu]$. 
    
    \begin{claim}
        For every ordinal $\gamma < \mu$, $c \restriction 
        (P_\gamma)^{[1]}$ is trivial.
    \end{claim}

    \begin{proof}
        Fix an ordinal $\gamma < \mu$, and note that $|P_\gamma| 
        < \mu$. We can therefore find $\delta < \mu$ such that, for 
        all $y \in (P_\gamma)^{[1]}$, $x_\delta$ does not appear in $c(y)$. 
        Since $c \restriction (P_\gamma)^{[1]}$ does extend to a coherent 
        family in $K^1[\mathbf{C}^\kappa \restriction P_{\delta+1}]$, namely 
        $c \restriction (P_{\delta+1})^{[1]}$, Lemma 
        \ref{Lemma: families do not extend in C} implies that 
        $c \restriction (P_\gamma)^{[1]}$ is trivial.   
    \end{proof}
    
    For each $0 < \gamma < \mu$, let $b^\gamma \in K^0[\textbf{C}^\kappa \upharpoonright P_\gamma]$ trivialize $c \upharpoonright (P_\gamma)^{[1]}$. For all $0 < \gamma 
    < \delta < \mu$, we know that $b^\gamma$ and $b^\delta \restriction 
    P_\gamma$ both trivialize $c \restriction (P_\gamma)^{[1]}$, and hence the family 
    $b^\gamma - (b^\delta \restriction P_\gamma) \in K^0[\mb{C}^\kappa \restriction 
    P_\gamma]$ is coherent. By Remark \ref{Remark: lim0 C}, we know that 
    $\dlim \mb{C}^\kappa \restriction P_\gamma = 0$. Thus, 
    $b^\gamma - (b^\delta \restriction P_\gamma) = 0$, and hence $b^\gamma \subseteq b^\delta$. 
    But then 
    \[
      b := \bigcup \{b^\gamma \mid 0 <  \gamma < \mu\} \in K^0[\mb{C}^\kappa \restriction 
      P_\mu]
    \]
    trivializes $c$, which is a contradiction.
    
	Now fix $n < \omega$ and suppose we have established the induction hypothesis for $n$. 
	We will prove it for $n+1$. Fix cardinals $\kappa \geq \mu > \omega_{n+1}$, and suppose 
	for the sake of contradiction that $c \in K^{n+2}[\mb{C}^\kappa \restriction P_\mu]$ is 
	coherent and nontrivial. As in the case n=0, Lemma 
	\ref{Lemma: families do not extend in C} implies 
	that, for each ordinal $\gamma< \mu$, there 
	exists $b^\gamma \in K^{n+1}[\textbf{C}^\kappa \restriction P_\gamma]$ trivializing 
	$c \restriction (P_\gamma)^{[n+2]}$.
	
	We recursively construct families $\tilde{b}^\gamma \in K^{n+1}[\textbf{C}^\kappa 
	\restriction P_\gamma]$ for $\omega_{n+1} \leq \gamma < \mu$ such that each 
	$\tilde{b}^\gamma$ trivializes $c \restriction (P_\gamma)^{[n+2]}$ and, for all 
	$\omega_{n+1} \leq \gamma < \delta < \mu$, we have $\tilde{b}^\gamma \subseteq 
	\tilde{b}^\delta$. Begin by setting $\tilde{b}^{\omega_{n+1}} = b^{\omega_{n+1}}$. 
	If $\omega_{n+1} < \delta < \mu$, $\delta$ is a limit ordinal, and we have defined 
	$\tilde{b}^\gamma$ for all $\omega_{n+1} \leq \gamma < \delta$, then let 
	$\tilde{b}^\delta = \bigcup \{\tilde{b}^\gamma \mid \omega_{n+1} \leq \gamma < \delta\}$. 
	
	Finally, suppose that $\omega_{n+1} \leq \gamma < \mu$ and we have 
    constructed $\tilde{b}^\gamma$; we describe how to construct 
	$\tilde{b}^{\gamma+1}$. Note that both $b^{\gamma+1} \restriction (P_\gamma)^{[n+1]}$ 
	and $\tilde{b}^\gamma$ trivialize $c \restriction (P_\gamma)^{[n+2]}$, and hence
	\[
	  \tilde{b}^\gamma - b^{\gamma+1} \restriction (P_\gamma)^{[n+1]} \in 
	  K^{n+1}[\mb{C}^\kappa \restriction P_\gamma]
	\]
	is coherent. By the induction hypothesis and the fact that $|\gamma| = \omega_{n+1}$, we have
	\[
	  \dlim^{n+1} \mb{C}^\kappa \restriction P_\gamma \cong \dlim^{n+1} \mb{C}^\kappa 
	  \restriction P_{\omega_{n+1}} = 0,
	\]
	which implies that $\tilde{b}^\gamma - b^{\gamma+1} \restriction (P_\gamma)^{[n+1]}$ 
	is trivial. Fix $d^\gamma \in K^n[\mb{C}^\kappa \restriction P_\gamma]$ trivializing 
	it. Fix $\hat{d}^\gamma \in K^n[\mb{C}^\kappa \restriction P_{\gamma+1}]$ 
    extending $d^\gamma$ (for instance, by letting $\hat{d}^\gamma(y) = 0$ for all 
	$y \in (P_{\gamma+1})^{[n]} \setminus (P_\gamma)^{[n]}$). Then 
	\[
	  \tilde{b}^{\gamma+1} := b^{\gamma+1} + (\partial^{n+1} \hat{d}^\gamma)
	\]
	is as desired.
	
	At the end of the construction, $\tilde{b} = \bigcup \{\tilde{b}^\gamma \mid 
	\omega_{n+1} \leq \gamma < \mu\}$ trivializes $c$, contradicting our assumption that 
	$c$ is nontrivial and completing the proof of the theorem.
\end{proof}

The next theorem will establish the other half of Theorem B.

\begin{theorem}\label{Thm: The derived limits of C do not vanish in the diagonal}
    For all $n < \omega$, $\dlim^{n+1} \mb{C}^{\omega_n} \neq 0$.
\end{theorem}

\begin{proof}
    We proceed by induction on $n$. Suppose that $n=0$. Since $\operatorname{cf}(P_\omega)=\omega$, there is a cofinal set $Q = \{q_j \mid j < \omega\} \subseteq P_\omega$ such that 
    $q_j < q_k$ for all $j < k < \omega$. Define $c \in K^1[\mb{C}^\omega \restriction Q]$ 
    by setting
    \[
      c(\langle q_j, q_k \rangle) = \sum_{i = j}^{k-1} q_i
    \]
    for all $j < k < \omega$. It is easily verified that $c$ is coherent and nontrivial and so, 
    by Fact \ref{fact: mitchell}, we have
    \[
      \dlim^1 \mb{C}^\omega \cong \dlim^1 \mb{C}^\omega \restriction Q \neq 0.
    \]    

    Now fix $n < \omega$ and suppose that we have proven the theorem for $n$; we will prove 
    it for $n+1$. In particular, we will build a nontrivial coherent $c \in 
    K^{n+2}[\mb{C}^{\omega_{n+1}}]$ by specifying 
    \[
      c^\gamma = c \restriction (P_\gamma)^{[n+2]}
    \]
    by recursion on $\gamma \in [\omega_n, \omega_{n+1})$. Throughout the construction, 
    we will maintain the assumption that, for all $\gamma \in [\omega_n,\omega_{n+1})$ 
    and all $y \in (P_\gamma)^{[n+2]}$, we have $c^\gamma(y) \in F[X_\gamma]$.
    
    To start, let $c^{\omega_n}(y) = 0$ for all $y \in (P_{\omega_n})^{[n+2]}$. If 
    $\delta \in (\omega_n, \omega_{n+1})$ is a limit ordinal and we have defined 
    $c^\gamma$ for all $\gamma \in [\omega_n, \delta)$, let 
    $c^\delta = \bigcup \{c^\gamma \mid \gamma \in [\omega_n,\delta)\}$.
    
    Suppose now that $\gamma \in [\omega_n,\omega_{n+1})$ and we have constructed 
    $c^\gamma$. We describe how to construct $c^{\gamma+1}$. First note that, by Fact 
    \ref{fact: goblot}, $c^\gamma$ is trivial, so we can fix $b^\gamma \in 
    K^{n+1}[\mb{C}^{\omega_{n+1}} \restriction P_\gamma]$ trivializing $c^\gamma$. Since 
    $c^\gamma(y) \in F[X_\gamma]$ for all $y \in (P_\gamma)^{[n+2]}$, we can choose $b^\gamma$ 
    so that $b^\gamma(y) \in F[X_\gamma]$ for all $y \in (P_\gamma)^{[n+1]}$.
    
    By the induction hypothesis, we know that $\dlim^{n+1} \mb{C}^\gamma \cong 
    \dlim^{n+1} \mb{C}^{\omega_n} \neq 0$, so fix a nontrivial coherent 
    $w^\gamma \in K^{n+1}[\mb{C}^\gamma]$. Notice that $w^\gamma$ remains nontrivial when 
    viewed as an element of $K^{n+1}[\mb{C}^{\omega_{n+1}} \restriction P_\gamma]$. 
    Now set $c^{\gamma+1} \restriction (P_\gamma)^{[n+2]} = c^\gamma$, and, 
    for all $y \in (P_{\gamma+1})^{[n+2]} \setminus (P_\gamma)^{[n+2]}$, set
    \[
      c^{\gamma+1}(y) = \begin{cases}
        (-1)^{n+2} \left( b^\gamma(y^{n+2}) - (w^\gamma(y^{n+2}))x_\gamma \right) & 
        \text{if } y^{n+2} \in (P_\gamma)^{[n+1]}\\ 
        0 & \text{otherwise.}
      \end{cases}
    \]
    Using the fact that $b^\gamma$ trivializes $c^\gamma$ and $w^\gamma$ is coherent, 
    it is straightforward to check that $c^{\gamma+1}$ thus defined is coherent and that 
    $c^{\gamma+1}(y) \in F[X_{\gamma+1}]$ for all $y \in (P_{\gamma+1})^{[n+2]}$, as desired.
    
    This completes the construction of $c$. Since each $c^\gamma$ is coherent, $c$ is coherent 
    as well. To see that it is nontrivial, suppose for the sake of contradiction that 
    $b \in K^{n+1}[\mb{C}^{\omega_n+1}]$ trivializes $c$. By the regularity of 
    $\omega_{n+1}$, we can find a limit ordinal $\gamma \in [\omega_n,\omega_{n+1})$ 
    such that $b(y) \in F[X_\gamma]$ for all $y \in (P_\gamma)^{[n+1]}$.
    
    Now define $d \in 
    K^n[\mb{C}^{\omega_n+1} \restriction P_\gamma]$ by letting, for all $y \in 
    (P_\gamma)^{[n]}$,
    \[
      d(y) := \sum_{i=0}^n (-1)^{i+1} b\left(y \pcon{i} x^2_\gamma\right).
    \]
    Temporarily fix $y \in (P_\gamma)^{[n+1]}$. By our construction of $c$, we know that, for all 
    $i < n+1$, we have $c(y \pcon{i} x^2_\gamma) = 0$. Thus, as in the proof of Lemma 
    \ref{Lemma: families do not extend in C},
     \begin{align*}
        (-1)^{n+1}c(y \pcon{n+1} x^2_\gamma) &= \sum_{i=0}^{n+1} (-1)^i 
        c(y \pcon{i} x^2_\gamma) \\
        &= \sum_{i=0}^{n+1} (-1)^i (\partial^{n+2} b)(y \pcon{i} x^2_\gamma) \\
        & = (\partial^{n+1} d)(y) - b(y) + b(y(0)x^2_{\gamma}, \ldots, y(n+1)x^2_\gamma).
    \end{align*}
    By our construction of $c$, we know that
    \[
      (-1)^{n+1}c(y \pcon{n+1} x^2_\gamma) = (w^\gamma(y))x_\gamma - b^\gamma(y) .
    \]
    Combining this with the previous equation then yields 
    \begin{align} \label{align: cancelling}
      (w^\gamma(y))x_\gamma - b^\gamma(y) = (\partial^{n+1} d)(y) - b(y) + 
      b(y(0)x^2_{\gamma}, \ldots, y(n+1)x^2_\gamma).
    \end{align}

    For all polynomials $u \in F[X_{\omega_{n+1}}]$, let $(u)_{x_\gamma}$ denote the result 
    of first removing all terms from $u$ that do not contain $x_\gamma$, and then dividing 
    what is left by $x_\gamma$ (e.g., if $\alpha < \beta < \gamma < \omega_{n+1}$ and 
    $u = a_0 x_\alpha x_\gamma^2 + a_1 x_\gamma + a_2 x_\alpha x_\beta$, then 
    $(u)_{x_\gamma} = a_0 x_\alpha x_\gamma + a_1$).
    Recall that we chose $\gamma$ so that $x_\gamma$ does not appear in $b(y)$ and, by 
    our choice of $b^\gamma$ in the construction of $c$, it does not appear in $b^\gamma(y)$ 
    either. Thus, applying $(\cdot)_{x_\gamma}$ to both sides of line (\ref{align: cancelling}) 
    yields
    \begin{align} \label{align: trivializing}
      w^\gamma(y) = \left( (\partial^{n+1} d)(y) \right)_{x_\gamma} + 
      \left(b(y(0)x^2_{\gamma}, \ldots, y(n+1)x^2_\gamma)\right)_{x_\gamma}.
    \end{align}
    We know that $\left(b(y(0)x^2_{\gamma}, \ldots, y(n+1)x^2_\gamma)\right)_{x_\gamma} 
    \in \langle y(0)x_\gamma \rangle$ and, therefore, $x_\gamma$ appears in all of its 
    terms. 
    
    For all $y \in P_\gamma^{[n]}$, let $\tilde{d}(y)$ be the result of removing all 
    terms containing $x_\gamma$ from $(d(y))_{x_\gamma}$. Because $x_\gamma$ does not 
    appear in $w^\gamma(y)$ for all $y \in P_\gamma^{[n+1]}$, it then follows from 
    line (\ref{align: trivializing}) that $\tilde{d} \in 
    K^n[\mb{C}^{\omega_{n+1}} \restriction P_\gamma]$ trivializes $w^\gamma$, contradicting 
    the fact that we chose $w^\gamma$ to be nontrivial. Thus $c$ itself must be nontrivial, 
    completing the proof of the theorem.
\end{proof}

As an immediate consequence of these two results and Fact \ref{fact: goblot}, we obtain the 
following theorem:

\begin{corollary}\label{Coro: The derived limits of C do not vanish only in the diagonal}
    For all $n < \omega$ and all cardinals $\kappa$, we have $\dlim^{n+1} \mb{C}^\kappa \neq 0$ if and only if $\kappa = \omega_{n}$.
\end{corollary}

Recalling the fact that $\dlim^n \mb{A}^\kappa \cong \dlim^{n+1} \mb{C}^\kappa$ for all 
$0 < n < \omega$ and all cardinals $\kappa$, we obtain the following corollary, yielding 
Theorem B.

\begin{corollary}\label{Coro: The derived limits of A do not vanish only in the diagonal}
    For all $0 < n < \omega$ and all cardinals $\kappa$, we have $\dlim \mb{A}^\kappa 
    \neq 0$ if and only if $\kappa = \omega_n$.
\end{corollary}

\bibliographystyle{plain}
\bibliography{gmL}

@book {mardesic_book,
    AUTHOR = {Marde\v{s}i\'{c}, Sibe},
     TITLE = {Strong shape and homology},
    SERIES = {Springer Monographs in Mathematics},
 PUBLISHER = {Springer-Verlag, Berlin},
      YEAR = {2000},
     PAGES = {xii+489},
      ISBN = {3-540-66198-0},
   MRCLASS = {55N07 (54C56 55N35 55P55)},
  MRNUMBER = {1740831},
MRREVIEWER = {Leonard\ R.\ Rubin},
       DOI = {10.1007/978-3-662-13064-3},
       URL = {https://doi.org/10.1007/978-3-662-13064-3},
}

@article {goblot,
    AUTHOR = {Goblot, R\'emi},
     TITLE = {Sur les d\'eriv\'es de certaines limites projectives.
              {A}pplications aux modules},
   JOURNAL = {Bull. Sci. Math. (2)},
  FJOURNAL = {Bulletin des Sciences Math\'ematiques. 2e S\'erie},
    VOLUME = {94},
      YEAR = {1970},
     PAGES = {251--255},
      ISSN = {0007-4497},
   MRCLASS = {18.20 (16.00)},
  MRNUMBER = {274557},
MRREVIEWER = {Chr.\ U.\ Jensen},
}

@article {emmanouil,
    AUTHOR = {Emmanouil, Ioannis},
     TITLE = {Mittag-{L}effler condition and the vanishing of
              {$\varprojlim^1$}},
   JOURNAL = {Topology},
  FJOURNAL = {Topology. An International Journal of Mathematics},
    VOLUME = {35},
      YEAR = {1996},
    NUMBER = {1},
     PAGES = {267--271},
      ISSN = {0040-9383},
   MRCLASS = {18A30 (18G10)},
  MRNUMBER = {1367284},
MRREVIEWER = {Kenneth\ A.\ Brown},
       DOI = {10.1016/0040-9383(94)00056-5},
       URL = {https://doi.org/10.1016/0040-9383(94)00056-5},
}

@article {mitchell_cohomological_dimension,
    AUTHOR = {Mitchell, Barry},
     TITLE = {The cohomological dimension of a directed set},
   JOURNAL = {Canadian J. Math.},
  FJOURNAL = {Canadian Journal of Mathematics. Journal Canadien de
              Math\'ematiques},
    VOLUME = {25},
      YEAR = {1973},
     PAGES = {233--238},
      ISSN = {0008-414X,1496-4279},
   MRCLASS = {18G20},
  MRNUMBER = {371996},
MRREVIEWER = {Howard\ B.\ Stauffer},
       DOI = {10.4153/CJM-1973-023-0},
       URL = {https://doi.org/10.4153/CJM-1973-023-0},
}

@article {nobeling,
    AUTHOR = {N\"obeling, Georg},
     TITLE = {\"Uber die {D}erivierten des {I}nversen und des direkten
              {L}imes einer {M}odulfamilie},
   JOURNAL = {Topology},
  FJOURNAL = {Topology. An International Journal of Mathematics},
    VOLUME = {1},
      YEAR = {1962},
     PAGES = {47--61},
      ISSN = {0040-9383},
   MRCLASS = {18.20 (16.90)},
  MRNUMBER = {138666},
MRREVIEWER = {M.\ F.\ Atiyah},
       DOI = {10.1016/0040-9383(62)90095-2},
       URL = {https://doi.org/10.1016/0040-9383(62)90095-2},
}

@article {roos,
    AUTHOR = {Roos, Jan-Erik},
     TITLE = {Sur les foncteurs d\'eriv\'es de {$\underleftarrow\lim$}.
              {A}pplications},
   JOURNAL = {C. R. Acad. Sci. Paris},
  FJOURNAL = {Comptes Rendus Hebdomadaires des S\'eances de l'Acad\'emie des
              Sciences},
    VOLUME = {252},
      YEAR = {1961},
     PAGES = {3702--3704},
      ISSN = {0001-4036},
   MRCLASS = {18.20},
  MRNUMBER = {132091},
MRREVIEWER = {A.\ Dold},
}

@article {menas,
    AUTHOR = {Menas, Telis K.},
     TITLE = {On strong compactness and supercompactness},
   JOURNAL = {Ann. Math. Logic},
  FJOURNAL = {Annals of Mathematical Logic},
    VOLUME = {7},
      YEAR = {1974/75},
     PAGES = {327--359},
      ISSN = {0003-4843},
   MRCLASS = {02K35},
  MRNUMBER = {357121},
MRREVIEWER = {Keith\ Devlin},
       DOI = {10.1016/0003-4843(75)90009-1},
       URL = {https://doi.org/10.1016/0003-4843(75)90009-1},
}

@misc{raul_personal,
    author       = {Alvite Paz\'{o}, Ra\'{u}l},
    title        = {Personal communication},
    year         = {2025},
  }

@article {svhdl,
    AUTHOR = {Bergfalk, Jeffrey and Lambie-Hanson, Chris},
     TITLE = {Simultaneously vanishing higher derived limits},
   JOURNAL = {Forum Math. Pi},
  FJOURNAL = {Forum of Mathematics. Pi},
    VOLUME = {9},
      YEAR = {2021},
     PAGES = {Paper No. e4, 31},
      ISSN = {2050-5086},
   MRCLASS = {03E05 (03E55 03E75 55N07 55N40)},
  MRNUMBER = {4275058},
       DOI = {10.1017/fmp.2021.4},
       URL = {https://doi.org/10.1017/fmp.2021.4},
}

@article {gray,
    AUTHOR = {Gray, Brayton I.},
     TITLE = {Spaces of the same {$n$}-type, for all {$n$}},
   JOURNAL = {Topology},
  FJOURNAL = {Topology. An International Journal of Mathematics},
    VOLUME = {5},
      YEAR = {1966},
     PAGES = {241--243},
      ISSN = {0040-9383},
   MRCLASS = {55.40},
  MRNUMBER = {196743},
MRREVIEWER = {J.\ F.\ Adams},
       DOI = {10.1016/0040-9383(66)90008-5},
       URL = {https://doi.org/10.1016/0040-9383(66)90008-5},
}

@misc {kurepa_cc,
  author = {Basak, Dianthe and Casarosa, Matteo and Lambie-Hanson, Chris 
  and Marun, Pedro and Veli\v{c}kovi\'{c}, Boban and Vignati, Alessandro},
  title = {Higher derived limits, {K}urepa families, and {C}hang's 
  conjecture},
  year = {2026},
  note = {preprint, available at arxiv.org/abs/2611.18011}
}

@book {jech,
    AUTHOR = {Jech, Thomas},
     TITLE = {Set theory},
    SERIES = {Springer Monographs in Mathematics},
      NOTE = {The third millennium edition, revised and expanded},
 PUBLISHER = {Springer-Verlag, Berlin},
      YEAR = {2003},
     PAGES = {xiv+769},
      ISBN = {3-540-44085-2},
   MRCLASS = {03Exx (03-01 03-02)},
  MRNUMBER = {1940513},
MRREVIEWER = {Eva\ Coplakova},
}

@book {weibel,
    AUTHOR = {Weibel, Charles A.},
     TITLE = {An introduction to homological algebra},
    SERIES = {Cambridge Studies in Advanced Mathematics},
    VOLUME = {38},
 PUBLISHER = {Cambridge University Press, Cambridge},
      YEAR = {1994},
     PAGES = {xiv+450},
      ISBN = {0-521-43500-5; 0-521-55987-1},
   MRCLASS = {18-01 (16-01 17-01 20-01 55Uxx)},
  MRNUMBER = {1269324},
MRREVIEWER = {Kenneth\ A.\ Brown},
       DOI = {10.1017/CBO9781139644136},
       URL = {https://doi.org/10.1017/CBO9781139644136},
}

@misc {raul_paper,
  author = {Alonso Tarr\'{i}o, Leovigildo and Alvite-Paz\'{o}, Ra\'{u}l 
  and Jerem\'{i}as L\'{o}pez, Ana},
  title = {Local homology and cohomology on {T}homason subsets},
  note = {in preparation},
  year = {2026}
}

\end{document}